\documentclass[12pt]{article}
\usepackage{graphicx} 
\usepackage{amsmath}
\usepackage{amsfonts}
\usepackage{bm}
\usepackage{lineno}
\usepackage{comment}
\usepackage[margin=1.0in]{geometry}
\usepackage{hyperref}
\usepackage{enumitem}
\usepackage{wrapfig}
\usepackage{booktabs}
\usepackage{mathptmx}        
\usepackage{helvet}          
\usepackage{courier}         
\usepackage{type1cm}        

\usepackage{makeidx}         
\usepackage{graphicx}        
\usepackage{multicol}        
\usepackage[bottom]{footmisc}

\usepackage{amsmath,amssymb,bbm}
\usepackage{graphicx}
\usepackage[utf8]{inputenc}
\usepackage{url}
\usepackage{microtype}
\usepackage{import}
\usepackage{color}
\usepackage{epic}
\usepackage{tikz}
\usepackage{algpseudocode}
\usepackage{setspace}
\usepackage{tabularx}
\usepackage{array}

\usepackage{amsfonts}
\usepackage{psfrag}
\usepackage{epsfig}
\usepackage{multirow}
\usepackage{bm}
\usepackage{cite}
\usepackage{float}

\usepackage{mydef}

\DeclareMathAlphabet{\mathcal}{OMS}{cmsy}{m}{n}

\let\jmath=\undefined
\DeclareSymbolFont{jmathcmletters}{OML}{cmm}{m}{it}
\DeclareMathSymbol{\jmath}{\mathord}{jmathcmletters}{"7C}

\usepackage{float}
\usepackage{subcaption}
\usepackage{caption}
\usepackage{float}
\usepackage{makecell}

\DeclareMathOperator*{\argmax}{arg\,max}

\title{Gaussian process surrogates with predictive uncertainty for MHD flows in liquid metal fusion blankets: assessment in rectangular ducts with expansion\thanks{
This material is based upon work supported by the U.S. Department of Energy, Office of Advanced Scientific Computing Research and Office of Fusion Energy Sciences; and was performed at the Oak Ridge National Laboratory, which is managed by UT-Battelle, LLC under Contract No. De-AC05-00OR22725. 
The US government retains and the publisher, by accepting the article for publication, acknowledges that the US government retains a nonexclusive, paid-up, irrevocable, worldwide license to publish or reproduce the published form of this manuscript, or allow others to do so, for US government purposes. DOE will provide public access to these results of federally sponsored research in accordance with the DOE Public Access Plan (https://www.energy.gov/doe-public-access-plan).
}}
\author{Hoang Tran\thanks{Computer Science and Mathematics Division, Oak Ridge National Laboratory,
    Oak Ridge, TN 37831, USA, Email: \textup{\nocorr
      \texttt{tranha@ornl.gov}}
}, 
Yuchen Jiang\thanks{Fusion Energy Division, Oak Ridge National Laboratory,
    Oak Ridge, TN 37831, USA, Email: \textup{\nocorr
      \texttt{jiangy@ornl.gov}}
},      
Miroslav Stoyanov\thanks{Computer Science and Mathematics Division, Oak Ridge National Laboratory,
    Oak Ridge, TN 37831, USA, Email: \textup{\nocorr
      \texttt{stoyanovmk@ornl.gov}}
}, 
Cory Hauck\thanks{Computer Science and Mathematics Division, Oak Ridge National Laboratory,
    Oak Ridge, TN 37831, USA, Email: \textup{\nocorr
      \texttt{hauckc@ornl.gov}}
}, 
Sergey Smolentsev\thanks{Fusion Energy Division, Oak Ridge National Laboratory,
    Oak Ridge, TN 37831, USA, Email: \textup{\nocorr
      \texttt{smolentsevsy@ornl.gov}}
}}

\begin{document}

\maketitle



\begin{abstract}
The blanket is a key component in the design of a fusion reactor, with liquid metals being one of the most promising breeder choices. Accurate modeling of the associated magnetohydrodynamic (MHD) behavior is essential for reliable performance assessment. While high-fidelity MHD simulations provide detailed insight, their prohibitively high computational cost limits their utility in rapid parametric studies or optimization tasks. Surrogate modeling offers an efficient alternative by approximating these expensive simulations with data-driven models that can deliver predictions at negligible cost once trained. Building on our earlier work with simple rectangular straight duct MHD flows \cite{tran2025surrogate}, this study advances surrogate modeling to a more complex and practically relevant configuration: MHD flow in an electrically insulated duct with an expansion region that is representative of blanket inlet manifold geometries. We adopt Gaussian process (GP) regression as the surrogate of choice, as it is capable of learning smooth input-output maps from limited, unstructured training data and, unlike many other regression and interpolation approaches, naturally equips every prediction with an a posterior uncertainty estimate. The surrogates are trained on simulation data spanning
a wide range of Hartmann numbers ($\text{Ha}$), Reynolds numbers ($\text{Re}$), and expansion angles; and
their accuracy is  assessed against numerical solutions from full 3D simulations. We show that in regular flow regimes, the GPs trained from only $41$ samples achieve reasonable accuracy for the full pressure and velocity fields (below $10\%$ and $20\%$ relative $L^2$ errors respectively), as well as for scalar quantities of interest such as centerline pressure distributions and recirculation length. While accuracy is reduced in extreme regimes at high $\text{Ha}$ and/or $\text{Re}$, the GP-predicted error identifies low-accuracy predictions with an area under a receiver operating characteristic curve (AUROC) between $0.82$ and $0.91$, comparable to the PCA-based anomaly detector but requiring no ground-truth data at prediction time. These findings establish GP uncertainty as a practical confidence indicator for MHD surrogate models in liquid metal blankets and lay the groundwork for extending the methodology to even more realistic and large-scale blanket-relevant applications.

\end{abstract}

\section{Introduction}

Numerical methods such as finite-volume and finite-element are now routinely employed to help with the  design and perform analysis on breeding / cooling systems of a fusion power reactor \cite{doi:10.1080/15361055.2022.2116905}. 
Blankets, the most studied of which are liquid metal (LM) blankets \cite{ABDOU20152}, are among the most important components of  future fusion reactors, and sophisticated MHD analyses are needed to compute LM flows in  complex-shaped conduits. The main functions of a breeding blanket are: to breed tritium, to convert plasma energy into heat, and to shield sensitive fusion reactor components from neutron irradiation \cite{ABDOU20152}.  
To design a new blanket or to substantially improve the characteristics of an existing blanket concept, systematic computations of complicated MHD flows \cite{SMOLENTSEV20101196} are often needed in order to achieve a suitable blanket design, requiring a large computational cost \cite{doi:10.1080/15361055.2020.1751378, Mistrangelo_2025}. 
As a matter of fact, very few full blanket computations have been accomplished as each such computation can typically require many weeks (even months) of computation using modern supercomputers \cite{Chen_2020,Chen_2022, khodak2018dcll, gupta2026star, KAWCZYNSKI2016422, doi:10.1137/23M1582667,  SHADID20161, endeve2026vertexcfd}. 
Moreover, such computations are limited to steady operational regimes of the reactor. 
At the same time, the computations for the blanket subcomponents are more affordable, in some instances allowing for multiple parametric computations \cite{JIANG2024114262,JIANG2023113902}. 

The complexity of LM blanket simulations comes from several unique features. 
The main challenge is that LM flows in a blanket are strongly affected by a plasma-confining magnetic field (5-10 T), resulting in various 2-D and 3-D MHD effects; among these, a high MHD pressure drop presents the most important blanket feasibility issue \cite{fluids6030110}. 
Other challenges include complex blanket geometry and the need for multiple materials, with physical properties (e.g. electrical conductivity) that can vary over wide ranges. These materials includes the LM breeder itself, structural steel components, and other functional materials.

The principal purpose of using surrogate models \cite{forrester2008engineering} is to emulate expensive high-fidelity models by employing interpolatory or regressive fits of high-fidelity simulations. Due to cost, such surrogates are typically constructed using limited samples. However, once the surrogate is validated to achieve a sufficient level of accuracy, it can be evaluated with minimal computational cost.
Data driven surrogate models are widely used in a broad range of various industrial applications, such as water resource \cite{razavi2012review}, chemical engineering \cite{mcbride2019overview}, aerodynamic design \cite{zhang2021multi}. Compare to other fields, the adoption of surrogate modeling in fusion applications is relatively recent \cite{10.1063/1.5134126, dong2021deep, dasbach2023towards, li2025surrogate}. There are several features of a given blanket problem that may impact appropriateness of a given surrogate. These features include the number of parameters needed to specify the blanket design, the strength of the applied magnetic field, the associated  MHD flow physics, the speed of computations, the number of samples, and the availability of high-fidelity computational tools.    

In our earlier work \cite{tran2025surrogate}, we demonstrated the applicability of surrogate modeling for fully developed LM MHD flows in a straight duct with uniform rectangular cross-section, a case for which analytical solutions are available \cite{hunt1965magnetohydrodynamic,Shercliff_1953}. Building on this study, the present paper considers a more complex and practically relevant test case: MHD flow in a rectangular duct with an expansion region, a geometric feature that introduces additional flow  features not present in the straight duct. The relevance of this configuration stems from the fact that in many blanket concepts, LM-carrying ducts are not strictly uniform but include expansions, contractions, and junctions. These geometric features strongly influence pressure drop, flow distribution, and local electromagnetic effects. They help distribute the breeder into parallel poloidal ducts, and collect it after serving its functions in the blanket. The MHD pressure drop in such geometries is significant due to Lorentz forces and relevant 3D MHD effects, and the interaction between Hartmann layers (formed at walls perpendicular to the magnetic field) and side layers (at walls parallel to the field) becomes more complex in the presence of geometric changes. 

Unlike the uniform rectangular duct, no closed-form analytical solution is available for the expansion manifold problem, making high-fidelity three-dimensional numerical simulations necessary. However, because such simulations are computationally expensive, only a limited number of samples can be generated for training surrogate models, which makes the choice of surrogate method particularly critical. In this work, we adopt Gaussian process (GP) regression \cite{Rasmussen2006Gaussian, tran2025surrogate}, a flexible nonparametric framework that efficiently approximates smooth input-output maps without requiring large datasets and imposes no restriction on where the training samples locate, so that data supplied by practitioners can be used as given. More importantly, since the available simulation data cover a wide range of flow regimes, surrogate accuracy may be non-uniform across the parameter space: it is higher in regular regimes and where the training samples are concentrated, and lower where the data are sparse and/or exhibit anomalous behavior. A practitioner using the surrogate for design or optimization therefore needs to know not only what the surrogate predicts, but also where that prediction can be trusted. Deterministic surrogates cannot provide this information directly, but instead requires a separate step such as sensitivity analysis with perturbed training data. In contrast, a GP returns a posterior distribution rather than a point estimate, so every prediction is accompanied by an uncertainty estimate obtained at no additional cost. These estimates, however, rely on certain smoothness and statistical assumptions of the input-output map, which are set by the GP kernel. The present study therefore evaluates both the accuracy of the GP surrogate on this benchmark problem and the effectiveness of its predictive uncertainty as a confidence indicator, with the ultimate goal of extending the methodology to increasingly complex blanket-relevant MHD flows.

The remainder of this paper is organized as follows. Section~\ref{sec:problem} describes the liquid metal MHD problem. Section~\ref{sec:surrogate_method} presents the surrogate modeling approach and the training data, together with a brief review of GP regression. Section~\ref{sec:data_prep} covers the data preparation pipeline, including normalization, PCA-based dimensionality reduction, and anomaly detection. {Section~\ref{sec:results} presents the numerical experiments, encompassing surrogates for full pressure and velocity fields (Section~\ref{sec:results:full_field}) and other low-dimensional quantities of interest (Sections~\ref{sec:results:pressure_dist}-\ref{sec:results:recir_length}), followed by the assessment of GP predictive uncertainty as an indicator of surrogate accuracy (Section~\ref{sec:random_split}).} Finally, Section~\ref{sec:conclusion} summarizes the key findings and outlines directions for future work.

\section{Liquid metal magnetohydrodynamics problem in rectangular ducts with expansion}
\label{sec:problem}

We consider the MHD flow of a liquid metal in a rectangular duct with a gradual expansion. The duct widens at a prescribed expansion angle $\theta$, and three cases are investigated: $\theta = 45^\circ$, $60^\circ$, and $75^\circ$, each with fixed expansion ratio of $b^*/b=4$; see \eqref{eq:b} below.

\begin{figure}[H]
    \centering
    \includegraphics[width=0.6\textwidth]{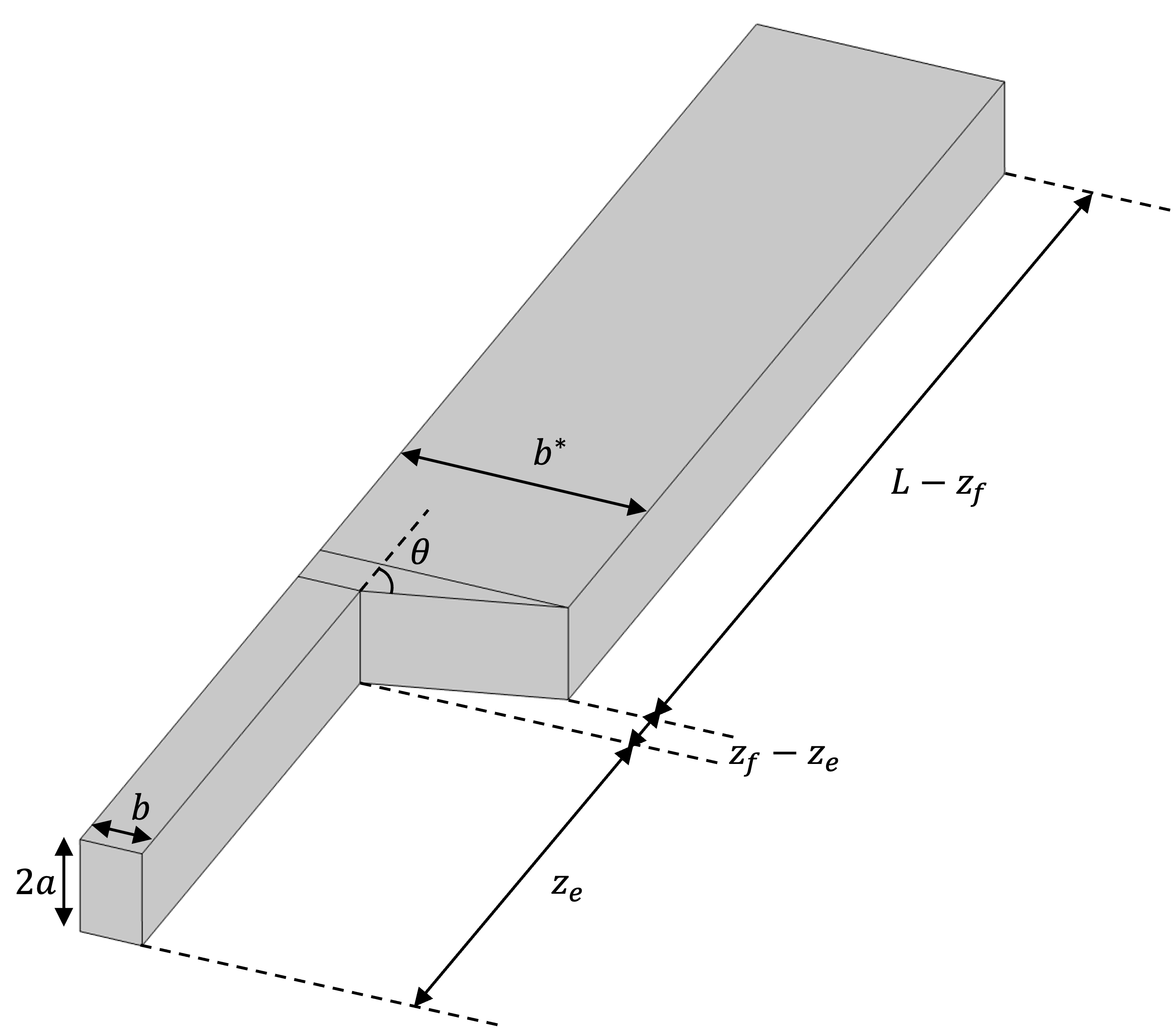}
    \caption{Illustrative sketch of the duct, including geometric details.}
    \label{fig:sketch}
\end{figure}

In particular, let $x,\,y$, and $z$ denote the horizontal, vertical, and streamwise directions. The fluid domain $\Omega$ is a rectangular duct of height $2a$ and inlet width $2b$, which expands linearly in the streamwise direction starting from $z=z_e$ until the half-width reaches $b^\ast = 4b$, after which the width remains constant at $2b^\ast$ up to the outlet at $z=L$. The expansion geometry can be expressed as
\begin{equation}
\label{eq:b}
b(z) =
\begin{cases}
b, & 0 \leq z < z_e, \\[6pt]
b + (z-z_e)\tan(\theta), & z_e \leq z < z_f, \\[6pt]
b^\ast, & z_f \leq z \leq L,
\end{cases}
\end{equation}
with $z_f = z_e + \frac{b^\ast-b}{\tan(\theta)}$. Accordingly, $\Omega$ is given explicitly by
$$
\Omega
=
\left\{
(x,y,z)\in\mathbb{R}^3 \;:\;
0 \le z \le L,\;
-a \le y \le a,\;
-b(z) \le x \le b(z)
\right\}.
$$
An illustrative sketch of the geometric details can be found in Figure~\ref{fig:sketch} which shows the definition of the half width, expansion angle and duct lengths.

We study an incompressible, electrically conducting LM with constant density $\rho$, dynamic viscosity $\mu$, and electrical conductivity $\sigma$, flowing in the duct under a uniformly imposed magnetic field $\bm{B}_0$ that is parallel to the direction of expansion, i.e., $z$-direction. The MHD problem is governed by the incompressible Navier--Stokes equations coupled with Ohm's law for moving conductors, as well as charge conservation:
\begin{subequations}
\begin{align}
\rho \left( \frac{\partial \bm{u}}{\partial t} + \bm{u}\cdot\nabla \bm{u} \right) &= -\nabla p + \mu \nabla^2 \bm{u} + \bm{J} \times \bm{B}_0, \label{eq:NS} \\
\nabla \cdot \bm{u} &= 0, \label{eq:incomp} \\
\bm{J} &= \sigma \left( -\nabla \phi + \bm{u} \times \bm{B}_0 \right), \label{eq:Ohm}\\
\nabla \cdot \bm{J} &= 0. \label{eq:charge}
\end{align}
\end{subequations}
Here $\bm{u}=(u_x,u_y,u_z)$ is the velocity vector, $p$ is the pressure, $\bm{J}$ is the electric current, and $\phi$ is the electric potential. Equation~\eqref{eq:NS} represents momentum balance, with the Lorentz force $\bm{J}\times\bm{B}_0$ capturing electromagnetic effects. Equation~\eqref{eq:incomp} enforces incompressibility, while \eqref{eq:Ohm} and \eqref{eq:charge} describe the induced current distribution in the conducting fluid.

At the duct inlet, a uniform velocity profile $\bm{u}=(0,0,U_0)$ is imposed, and no-slip boundary conditions $\bm{u} = \bm{0}$ are applied at all walls. At the outlet, we set the pressure $p=0$. All outer walls of the geometry have the electrical insulation boundary condition, i.e., $\bm {J} \cdot \bm{n} =0$
with $\bm{n}$ denoting the outward unit normal vector to the boundary. 
The gradual expansion introduces flow features not present in uniform ducts, including recirculation zones and non-uniform current distributions that strongly influence the MHD pressure drop, as shown in~\cite{JIANG2023113902}. In fusion-relevant applications, $\text{Ha}$ is typically very large ($\mathcal{O}(10^3$--$10^4)$), leading to the formation of thin Hartmann layers along walls perpendicular to $\bm{B}_0$ and side layers along parallel walls.


The MHD problem is characterized by several key non-dimensional parameters, including 
\begin{enumerate}[label=\roman*)]
\item the Hartmann number
    \begin{equation}
    \text{Ha} = B_0 d \sqrt{\frac{\sigma}{\mu}},
    \end{equation}
    which is the ratio of electromagnetic to viscous forces;
\item the Reynolds number 
    \begin{equation}
    \text{Re} = \frac{\rho U d}{\mu},
    \end{equation}
    which is the ratio of inertial to viscous forces in the flow; and
\item the magnetic Reynolds number
    \begin{equation}
    \text{Re}\textsubscript{m}= \mu_m \sigma U d,
    \end{equation}
    which is the ratio of magnetic induction to magnetic diffusion. 
\end{enumerate}
Here, $d$ is the characteristic length scale of the duct which corresponds to the half downstream large duct width in the direction parallel with the imposed magnetic field, $B_0$ is the magnitude of $\bm{B}_0$, $U$ is a reference velocity scale, and $\mu_m$ is the magnetic permeability.


\section{GP surrogate modeling approach and training data} 
\label{sec:surrogate_method}

In this effort, we investigate the capability of surrogate models to approximate quantities of interest (QoIs) from the expansion duct in Figure \ref{fig:sketch}, specifically when the simulation data is limited. QoIs are specific, measurable, typically low-dimensional output variables from the simulations that are critical for decision-making, analysis, or validating performance. Let $\bm{v} = (\text{Ha}, \text{Re}) \in \mathbb{R}^2$ denote the vector of system parameters, where $\text{Ha} >0$ is the Hartmann number and $\text{Re}>0$ is the Reynolds number, and let $f(\bm v)$ denote a model QoI depending on $\bm v$. 
A surrogate approximates
\begin{equation}
f: \bm{v} \mapsto f(\bm v)
\end{equation}
by a model $f_{\bm{\theta}}$, parameterized by a hyperparameter vector $\bm{\theta}$. 

We briefly describe the GP regression surrogate which is the focus of this study. A more complete presentation can be found in \cite{Rasmussen2006Gaussian, tran2025surrogate}. GP regression is a nonparametric, supervised learning method that is widely used for regression and classification. 
The underlying assumption of a GP is that the function $f$ is drawn from a multivariate normal distribution defined by a mean function $\mu$ and a covariance (kernel) function $k$, parameterized by a hyperparameter vector $\bm \theta$:
\begin{equation}
f\sim\mathcal{GP}\!\left(\mu,k_{\bm\theta}\right),
\qquad
\mu(\bm v) = \mathbb{E}[f(\bm v)],
\qquad
k_{\bm\theta}(\bm v,\bm v') = \operatorname{Cov}[f(\bm v),f(\bm v')]
\end{equation}
Thus, a GP defines a distribution over functions whose smoothness, periodicity, or overall shape are determined by the kernel $k$. 

Given training samples $\{(\bm v_i, f(\bm v_i))\}_{i=1}^N$, $k_{\bm{\theta}}$ is trained by tuning $\bm \theta$ to maximize the marginal likelihood. Let $\bm V = [\bm v_1,\ldots,\bm v_N]$ be the training inputs and $\bm f = [f(\bm v_1),\ldots,f(\bm v_N)]^\top$ the corresponding outputs. 
The covariance matrix $\bm K_{\bm \theta}$ is defined by 
\begin{equation}
[K_{\bm \theta}]_{ij} = k_{\bm \theta}(\bm v_i,\bm v_j).
\end{equation}
Following \cite[Chapter~2]{Rasmussen2006Gaussian}, we determine the hyperparameters $\bm \theta_*$ by maximizing the log marginal likelihood:
\begin{equation}
\label{eq:theta-opt}
\bm \theta_* = \argmax_{\bm{\theta}}\{\log p(\bm f \mid \bm V,\bm \theta)\} 
,
\end{equation}
where
\begin{equation}
\label{eq:log-likelihood}
\log p(\bm f \mid \bm V,\bm \theta) 
= -\tfrac{1}{2} \bm f^T \bm [K_{\bm \theta}]^{-1} \bm f 
- \tfrac{1}{2} \log |\bm K_{\bm \theta}| 
- \tfrac{1}{2} N \log (2\pi).
\end{equation}
The optimization in \eqref{eq:theta-opt} is typically performed using gradient-based methods such as L-BFGS.  

Once trained, the GP makes predictions at a new input $\bm v'$ in the form of a normal distribution,
\begin{equation}
f_{\bm \theta_*} (\bm v')  \sim \mathcal{N}(\mu', (\sigma')^2),
\end{equation}
where the predictive mean $\mu'$ and predictive variance $\sigma'$ are given by
\begin{equation}
\mu' = k_{\bm \theta_*}(\bm v', \bm V) \bm [K_{\bm \theta_*}]^{-1} \bm f
\quad\text{and}\quad
(\sigma')^2 = k_{\bm \theta_*}(\bm v', \bm v') - k_{\bm \theta_*}(\bm v', \bm V)\, \bm [K_{\bm \theta_*}]^{-1}\, k_{\bm \theta_*}(\bm V, \bm v').
\end{equation}
Note that
$
k_{\bm{\theta}}(\bm v', \bm V)
= [k_{\bm{\theta}}(\bm v', \bm v_1), \ldots,
k_{\bm{\theta}}(\bm v', \bm v_N)]
$
and
$k_{\bm{\theta}}(\bm V, \bm v')
= k_{\bm{\theta}}(\bm v', \bm V)^\top
$
when an argument of $k_{\bm{\theta}}$ is the set $\bm V$.
{The variance provides a natural measure of uncertainty in the prediction. }

In this work, we employ a Mat\'{e}rn-5/2 kernel with automatic relevance determination (ARD).  It is given by
\begin{equation}
    k_{\bm\theta}(\bm{v}, \bm{v}') = \sigma^2\!\left(1 + \sqrt{5}\,r + 
    \frac{5r^2}{3}\right)\exp\!\left(-\sqrt{5}\,r\right) + 
    \nu^2\,\delta(\bm{v},\bm{v}'),
\end{equation}
where 
\begin{equation}
r = \left(\sum_{l=1}^{2} {([\bm{v}]_l - [\bm{v}']_l)^2}/{\ell_l^2}\right)^{1/2}
\end{equation}
is the 
ARD-weighted distance with one length scale $\ell_l$ per input dimension, $[\bm{v}]_l$ denotes the $l$-th component of $\bm{v}$, $\sigma^2$ is the signal 
variance, $\nu^2$ is the noise variance, and $\delta$ is the Kronecker 
delta. Thus the kernel hyperparameter vector is $\bm\theta = (\sigma^2, \ell_1, \ell_2, \nu^2)$. The GP approach is implemented and tested using the \texttt{scikit-learn} package in Python.

To construct the surrogate, we select a set of samples $\{\bm{v}_i\}_{i=1}^N$ and evaluate the corresponding QoI outputs $\{f(\bm{v}_i)\}_{i=1}^N$ using high-fidelity simulations. These data are divided into a training set, used to determine $\bm{\theta}_*$, and a testing set, used to assess the constructed surrogate on unseen system parameters. The surrogate is considered successful if it accurately predicts QoIs for parameters not included in the training data.

The QoIs in this study include:
\begin{itemize}
    \item {Full pressure field} $p=p(x,y,z)$ and {streamwise velocity field} ${u}_z=u_z(x,y,z)$, resolved on the computational mesh. These fields provide complete spatial information and enable the reconstruction of local quantities such as wall stresses as well as the centerline pressure and velocity distributions discussed below.  

\item {Centerline pressure distribution}, defined as the streamwise profile of the
pressure sampled along the duct centerline
\begin{align}
\label{def:p_centerline}
p_c(z) \;=\; p(x_c,y_c,z),
\end{align}
where $(x_c,y_c)$ denotes the center of the cross-section.

    \item {Recirculation length}, defined as the streamwise distance from the starting point of the expansion $z_e$ to the reattachment point $z_r$, where the centerline streamwise velocity recovers to zero:
\begin{align}
\label{def:r_length}
    L_r = z_r - z_e.
\end{align}

\end{itemize}

\begin{wrapfigure}{r}{0.4\textwidth}   %
    \centering
    \vspace{-18pt} 
    \includegraphics[width=0.37\textwidth]{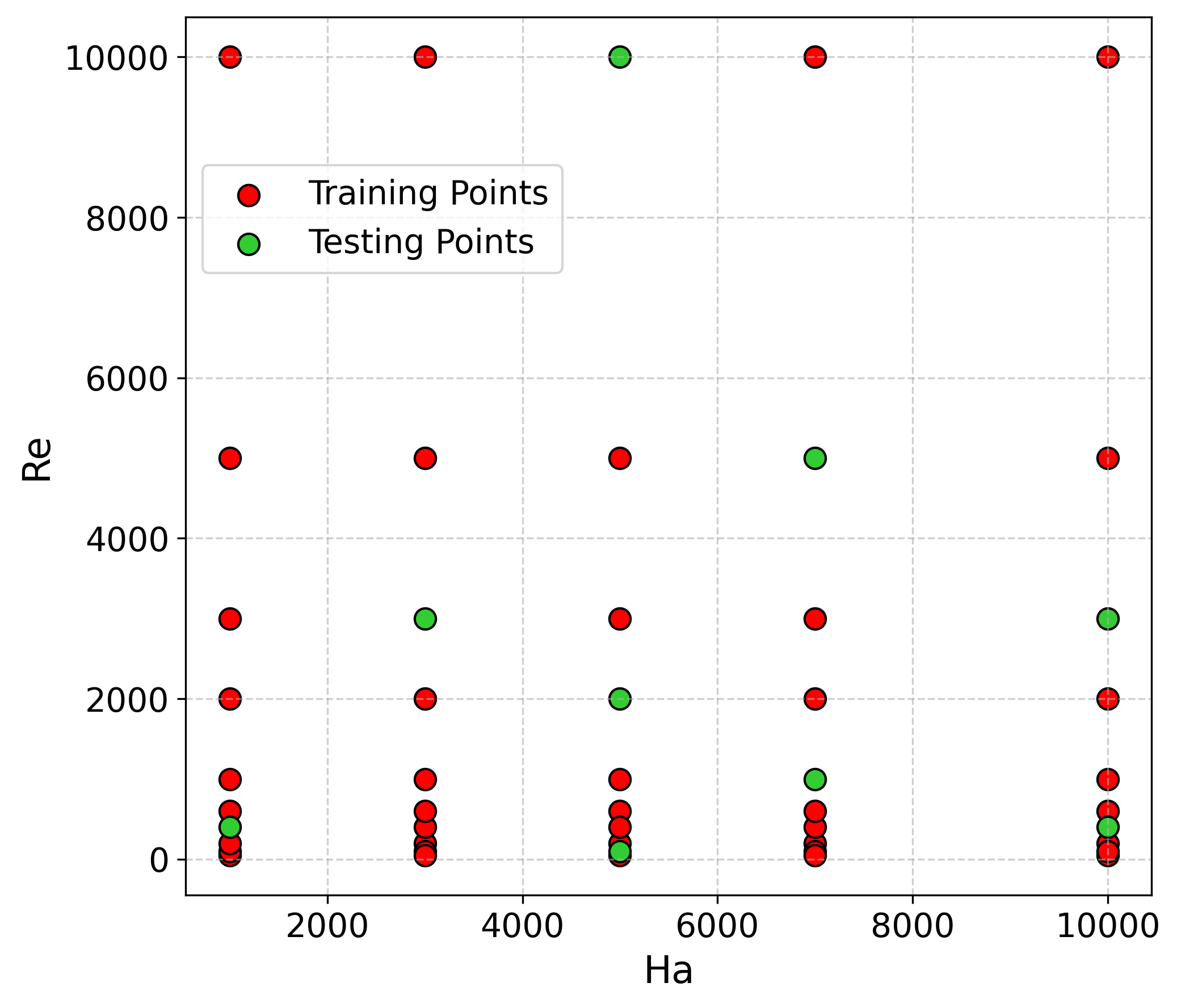}
    \caption{Distribution of all samples in the $(\text{Ha}, \text{Re})$ parameter space and a training–testing division used in the numerical experiments.}
    \label{fig:all_data}
    \vspace{0pt} 
\end{wrapfigure}

To examine the role of geometry, three expansion angles are considered: $45^\circ$, $60^\circ$, and $75^\circ$. For each case, we have 50 simulations with parameters $(\text{Ha},\text{Re})$ sampled on a two-dimensional grid  covering
\begin{equation}
\text{Ha} \in [1000, 10000], \qquad \text{Re} \in [50,10000].
\end{equation}
The data was acquired from a previous study \cite{JIANG2023113902}. As described therein, a total of 150 simulations were performed using a DELL workstation, which took roughly 12 months. Each simulation used a mesh  220,000 -- 300,000 gridpoints, and ran on 16 cores. A fully coupled Newton solver was used to solve the nonlinear system while the PARDISO solver was used for the linear iterations. The double dogleg method \cite{dennis1996numerical} was used as a nonlinear step control to avoid over-shooting out of the solution region. Eventually, the convergence residual was set to $10^{-6}$. From the finite element solutions, the pressure and velocity values are extracted at approximately $8 \times 10^5$ spatial locations, forming the field snapshots used in this work. The resulting dataset is partitioned into 41 samples for training the surrogate and 9 samples for testing its predictive accuracy. In Figure \ref{fig:all_data}, the set of all sample points is plotted with color used to illustrate an example of the division between training and testing samples.

\section{Data preparation}
\label{sec:data_prep}

Prior to surrogate construction, some data preprocessing steps are required.  First, we propose a suitable data normalization  (Section~\ref{sec:normalization}). Second, we perform a principal component analysis of the full pressure and velocity fields, in order to reduce the dimension of the representation (Section~\ref{sec:PCA}). This PCA uses only the training set, thereby avoiding data leakage from the test data. Prior to compression, these fields consist of $\mathcal{O}(8\times 10^5)$ discrete values and therefore cannot be handled by a direct surrogate. Third, we conduct an extensive anomaly detection (AD) procedure to better understand variations in the dataset (Section~\ref{sec:anomaly}). Since the simulation data are sparse and span a wide range of MHD parameters with possible numerical artifacts and shifts in flow regime, the understanding gained here helps us evaluate the performance of surrogates in the right context, specifically, how the anomalies affect surrogate accuracy. The AD also serves as a baseline for assessing the GP predictive uncertainty as an indicator of surrogate error. Indeed, while the anomaly score is computed from the entire dataset, including the ground-truth test simulations, the GP uncertainty is obtained from the training data alone and is therefore available before any simulation is run at the test parameters.

\subsection{Normalization}
\label{sec:normalization}

The overall magnitude of pressure and velocity vary widely over the selected ranges of Hartmann and Reynolds numbers. 
Normalization brings all simulation snapshots to a comparable scale, allowing the surrogate to focus on learning shape variations rather than the trivial amplitude scaling. 
Several different normalization strategies can be considered; the most natural choice is to divide each field by its global $L^2$ norm. 
However, since our key QoIs in this study involve pressure and velocity distributions along the duct centerline, we find that normalizing each field by its value at the centerline inlet (i.e., the origin of our coordinate system, see Figure \ref{fig:sketch}) results in superior results. 
For a given simulation, let $p_\text{inlet} = p(0,0,0)$ and $u_{z,\,\text{inlet}} = {u}_z(0,0,0)$ denote the pressure and streamwise velocity magnitude at the centerline inlet, respectively. 
The normalized fields are then ${p}/{p_\text{inlet}}$ and 
${{u}_z}/{u_{z,\,\text{inlet}}}$.
This step ensures that all simulation snapshots are expressed on the same scale. The normalization constants $p_\text{inlet}$ and $u_{z,\,\text{inlet}}$ will be learned separately, so that the original unnormalized quantities can be reconstructed. For simplicity, we use $p$ and $u_z$ for both the original and normalized fields; the meaning will be clear from the context.

\subsection{PCA representation of the data}
\label{sec:PCA}

In this section, we develop a principal component analysis (PCA) representation of the pressure and streamwise velocity fields, reducing their dimensionality from $\mathcal{O}(8\times 10^5)$ discrete values to at most 41 principal components, a limit set by the number of available training samples. This representation provides an efficient basis for surrogate modeling and enables accurate approximation of otherwise intractable high-dimensional MHD fields. Even if a practitioner is only interested in low-dimensional QoIs, such as the recirculation length or the centerline pressure distribution, the full field PCA representation and associated surrogate construction offer a more general and reusable framework, from which any desired QoI can be subsequently extracted without additional training.
This ensures flexibility and consistency across analyses that encompass both global and localized flow features.

We describe the PCA procedure using the pressure field $p$ as an example; the same formulation applies to the streamwise velocity field $u_z$. 
Let $p_i \in \mathbb{R}^n$ denote the normalized pressure field snapshot from the $i$-th simulation, where $n$ is the number of pointwise solution values, and let $\bar{p} = \sum_{i=1}^N{p_i}/{N} $ be the sample mean. 
The centered data matrix is constructed as 
\begin{equation}
X =
\begin{bmatrix}
p_1 - \bar{p} ~~|~~
p_2 - \bar{p}~~|~~
\cdots ~~|~~
p_N - \bar{p}
\end{bmatrix},
\end{equation}
from which the covariance matrix $C = \tfrac{1}{N-1}XX^\top$ is computed. Let $\Phi = [\phi_1, \dots,\phi_{N}]\in \mathbb{R}^{n \times N}$ and $ \Lambda = \mathrm{diag}(\lambda_1, \dots, \lambda_N)$ with $\lambda_1 \ge \lambda_2 \ge \cdots \ge \lambda_N$ solve the eigenvalue problem 
\begin{equation}
C \Phi = \Phi \Lambda.
\end{equation}
Then given an approximation rank $r \geq 1$, each snapshot $p_i$ is approximated by the formula
\begin{equation}
\label{eq:reduced_p}
p_i \approx p^r_i = \bar{p} + \Phi_r q_i^r,
\end{equation}
where $\Phi_r = [\phi_1, \dots,\phi_{r}]\in \mathbb{R}^{n \times r}$ and $q^r_i = \Phi_r^\top (p_i - \bar{p})$.

\begin{figure}[h]
    \centering
    \includegraphics[width=\textwidth]{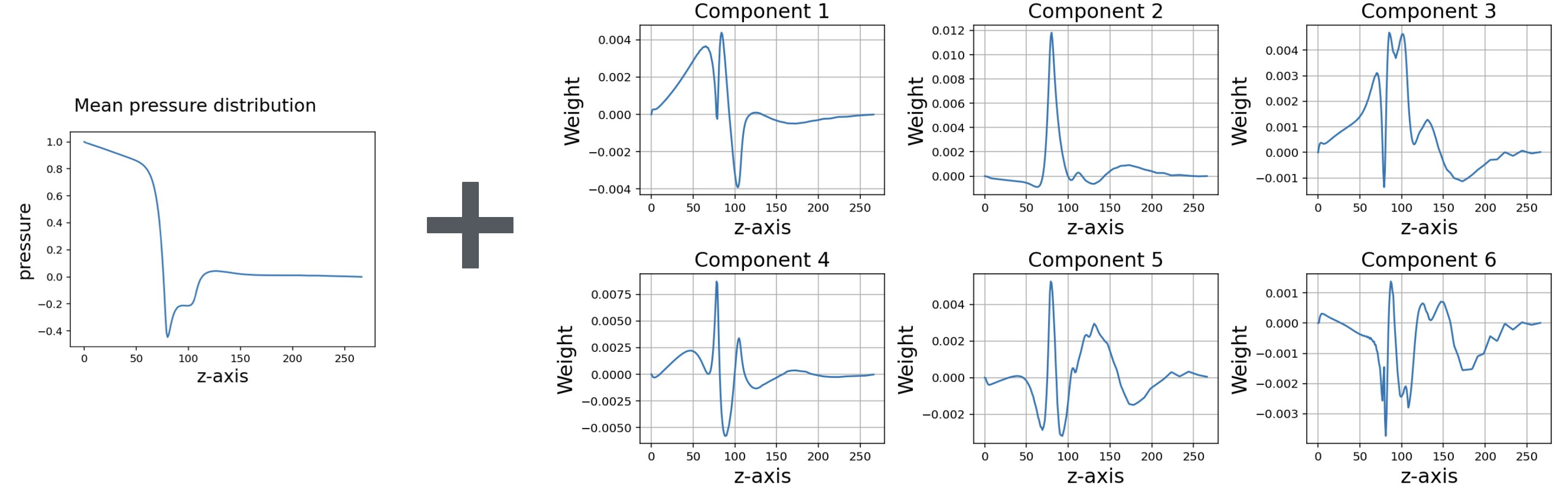}
    \caption{PCA representation of the pressure field for the $45^\circ$ expansion case. 
    Left: mean pressure distribution. 
    Right: leading PCA modes (1--6) capturing spatial variations in pressure.}
    \label{fig:PCA_modes}
\end{figure}

Figure~\ref{fig:PCA_modes} illustrates the PCA representation of the pressure field in the duct with $45^\circ$ expansion. For visualization purposes, the pressure distribution along the centerline is extracted from the full field. The left panel shows the mean pressure profile, while the six panels on the right depict the spatial variations of the leading PCA modes. The first few modes capture the dominant variations associated with the expansion and recirculation regions, whereas higher-order modes represent finer-scale fluctuations that contribute progressively less to the total variance.

\begin{figure}[!h]
    \centering
    \includegraphics[width=\textwidth]{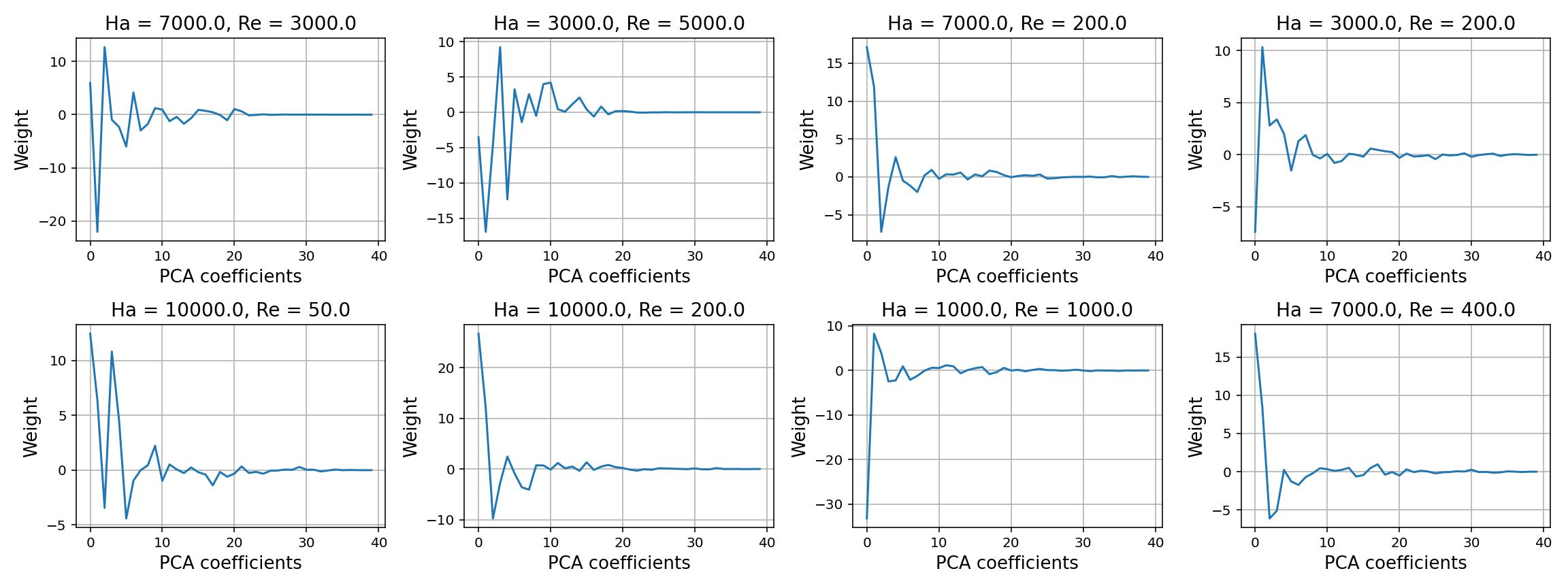}
    \caption{Magnitude of PCA coefficients for eight representative pressure simulations at different Hartmann ($\text{Ha}$) and Reynolds ($\text{Re}$) numbers. 
    The first few coefficients dominate the representation, highlighting the low intrinsic dimensionality of the simulation snapshots.}
    \label{fig:PCA_coefficients}
\vspace{10pt}
\end{figure}

Figure~\ref{fig:PCA_coefficients} presents the PCA coefficients for $8$ representative pressure simulations at various Hartmann ($\text{Ha}$) and Reynolds ($\text{Re}$) numbers. 
In most cases, the first $10$ to $15$ coefficients dominate the representation, indicating that a small number of modes are sufficient to reconstruct the essential flow structure. 
Variations in the leading coefficients correspond to variations in pressure and velocity across parameter regimes.

\begin{wrapfigure}{r}{0.35\textwidth}   %
    \centering
     \vspace{-15pt} 
    \includegraphics[width=0.35\textwidth]{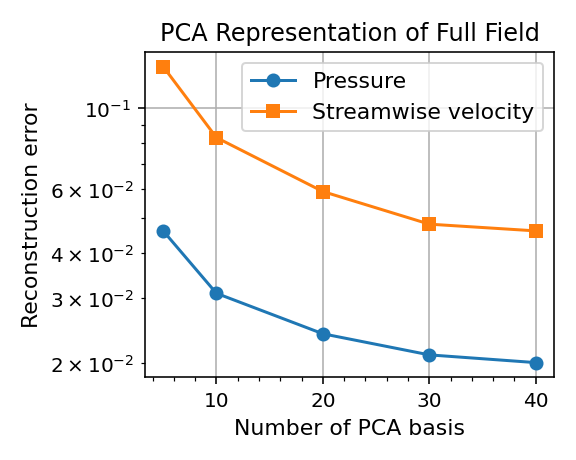}
    \caption{Reconstruction error in $L^2$-norm as a function of the number of retained PCA modes for pressure and velocity fields.}
    \label{fig:PCA_error}
    \vspace{-35pt} 
\end{wrapfigure}

To quantify the accuracy of the reduced representation, Figure~\ref{fig:PCA_error} shows the mean $L^2$-norm reconstruction error (defined as $\sum_{i=1}^N\|p^r_i - p_i\|_2/N$) as a function of the number of retained PCA modes ($r$) for both pressure and velocity fields. 
The error decreases monotonically with additional modes, reaching below $2\times10^{-2}$ for the pressure field and $6\times10^{-2}$ for the velocity field with 41 modes. 
The smaller reconstruction errors for pressure reflect its smoother spatial variation, whereas the larger errors for velocity indicate a greater spatial complexity.

Overall, the PCA decomposition provides a compact and interpretable representation of the MHD simulations, reducing the dimensionality by more than four orders of magnitude while preserving key flow features. 
This reduced-order basis forms the foundation for our surrogate modeling framework.

\subsection{Anomaly detection}
\label{sec:anomaly}

MHD codes are prone to producing solutions that are statistical outliers, arising from abrupt flow regime changes across the parameter space, or numerical artifacts due to under-resolved meshes and unstable iterative solvers. 
These outliers can distort PCA modes, inflate surrogate errors, and cause the surrogate to perform poorly. 
We apply an anomaly detection (AD) workflow to the {entire} dataset to inspect the data anomalies and provide the context for assessing the surrogate performance. 

We use two complementary statistical measures derived from PCA: the {Q-residual} and {Hotelling’s $T^2$} statistic \cite{Jackson01081979}. 
Using the PCA representation discussed in Section~\ref{sec:PCA}, AD relies on how well each simulation is represented in the reduced subspace. 
We now choose the subspace dimension $r$ so that leading eigenvalues
$\lambda_i$ account for at
least $99\%$ of the total variance, i.e., 
$\sum_{i=1}^{r}\lambda_i/\sum_{i=1}^N\lambda_i \geq 0.99$. 
The reduced form $p^r_i = \bar{p} + \Phi_r q_i^r$ in \eqref{eq:reduced_p} defines the following two diagnostics 

\begin{itemize}
    \item {$Q$-residual:} For each simulation sample $i$ with $1\le i\le N$,
    \begin{equation}
    Q_i = \| p_i - p^r_i \|_2^2,
    \end{equation}
    which quantifies the information lost when projecting $p_i$ onto the $r$-dimensional PCA subspace. 
    A large $Q$ indicates that the simulation data contains features not captured by the dominant PCA modes, suggesting an outlier with respect to the main data manifold.  

    \item {Hotelling's $T^2$ statistic:} For each simulation sample $i$ with $1\le i\le N$,
\begin{equation}
T^2_i = (q_i^r)^\top \Lambda_r^{-1} q_i^r,
\end{equation}
 which measures how far simulation $i$ lies from the mean in the PCA score space, scaled by the variance in each direction. 
    Large $T^2$ values indicate unusually extreme behavior along one or more principal components.

\end{itemize}
Taken together, $Q$ and $T^2$ provide complementary diagnostics: $Q$ highlights simulations poorly represented in the PCA subspace, while $T^2$ identifies those that are extreme but still well reconstructed. 
Combining them provides a robust framework for detecting both types of anomalies. 

\begin{figure}[h!]
    \centering
    \includegraphics[width=0.4\textwidth]{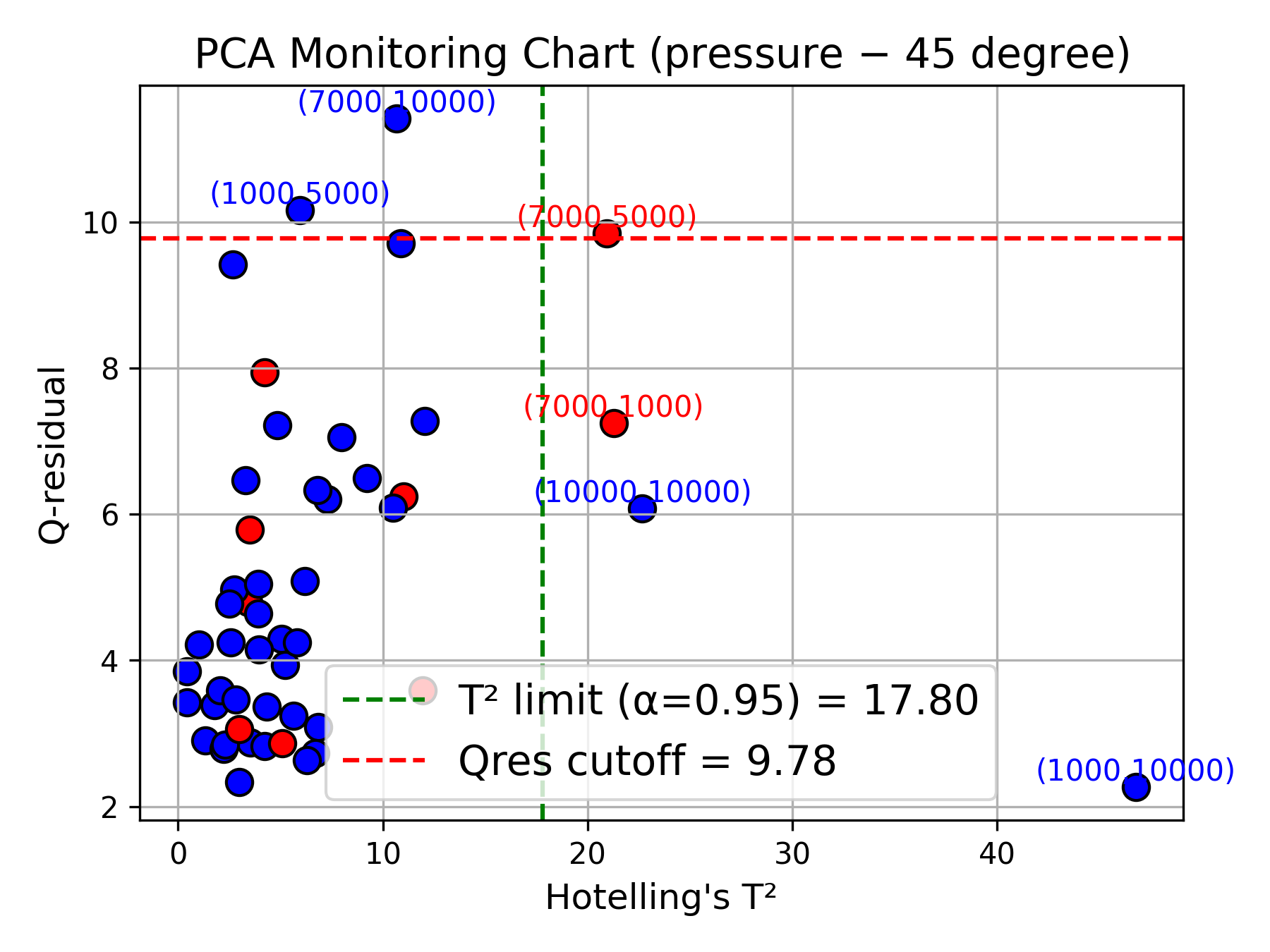} 
    \includegraphics[width=0.4\textwidth]{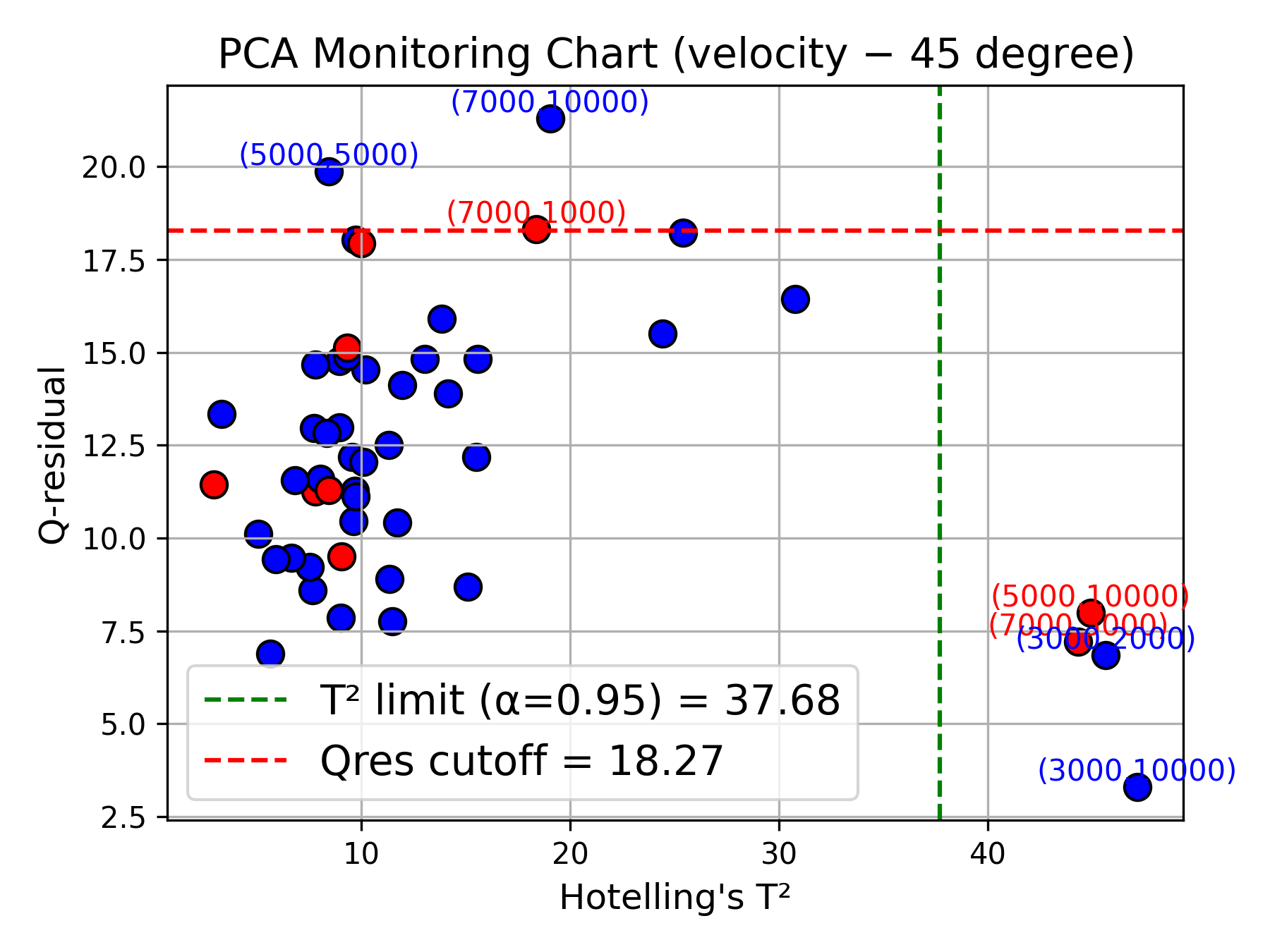} 
    \caption{PCA monitoring charts at expansion angles $\theta = 45^\circ$ for pressure (left) and velocity fields (right). Each point 
represents a simulation snapshot, with the $Q$-residual (vertical axis) and Hotelling's 
$T^2$ (horizontal axis) quantifying its deviation from the normal population. Dashed lines 
indicate the $Q$ threshold (red) and $T^2$ limit (green). Training and test samples are shown in blue and red, respectively. Snapshots 
exceeding either threshold are flagged as anomalous and annotated with their 
$(\text{Ha,Re})$ values.}
    \label{fig:PCA_45deg}
\end{figure}

Figures~\ref{fig:PCA_45deg} show the PCA monitoring charts for the pressure and velocity fields at expansion angles of $45^\circ$. In each plot, the $Q$-residual is plotted against Hotelling’s $T^2$, providing a two-dimensional diagnostic for global anomaly detection. For both fields, most simulations cluster within the admissible region, with only a small subset exceeding the $Q$ or $T^2$ thresholds and thus flagged as anomalous. The $Q$-residual threshold is set at the $95$th 
percentile of the observed residuals $\{Q_1,\ldots, Q_N\}$. The $T^2$ threshold follows from the F-distribution under multivariate normality assumption of the PCA score $q_i^r$, given as
$
    T^2_{\text{threshold}} = {r(N-1)}\, F_{\alpha}(r,\, N-r)/(N-r),
$
with confidence level $\alpha = 0.95$. These choices of hyperparameters follow standard practice in statistical process control~\cite{Nomikos01021995,WISE19951}.


A closer inspection of the tagged simulations reveals that anomalies are not uniformly distributed across the parameter space. They occur more frequently at either very high Hartmann numbers (e.g., $\text{Ha}=7000$ or $10000$) combined with relatively low Reynolds numbers (e.g., $\text{Re}=1000$), or at moderate Hartmann numbers with very large Reynolds numbers (e.g., $\text{Ha}=3000$--$5000$, $\text{Re}=10000$). This suggests that the flow responses under these parameter regimes are either more complex or less well captured by the reduced PCA basis, making them more susceptible to being flagged as outliers.  

To define a single AD indicator for the surrogate evaluation, we combine the two statistics into one score. We first normalize $Q$ and $T^2$ by their respective thresholds, and then define the combined PCA score of simulation $i$ as
\begin{equation}
  S_i = \max\!\left( \frac{T^2_i}{T^2_{\text{threshold}}},\;
                     \frac{Q_i}{Q_{\text{threshold}}} \right),
  \label{eq:combined_pca_score}
\end{equation}
where $T^2_{\text{threshold}}$ and $Q_{\text{threshold}}$ are defined above. A value $S_i > 1$ means that simulation $i$ exceeds at least one of the two control limits and is thus flagged as anomalous, so the score is interpretable with the threshold of $1$ separating normal from anomalous behavior. 

\begin{figure}[h]
    \centering
    \includegraphics[width=0.4\textwidth]{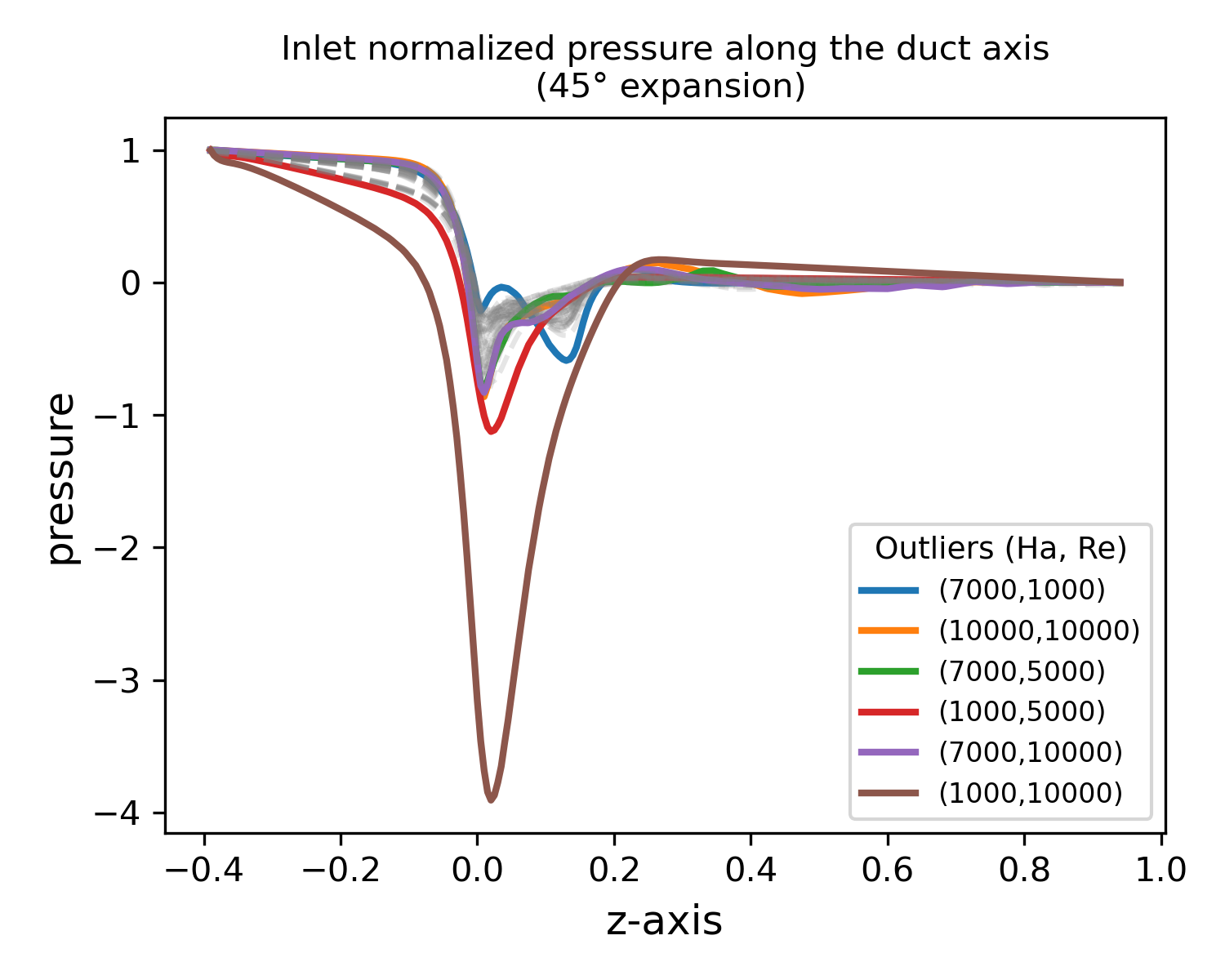} 
    \includegraphics[width=0.4\textwidth]{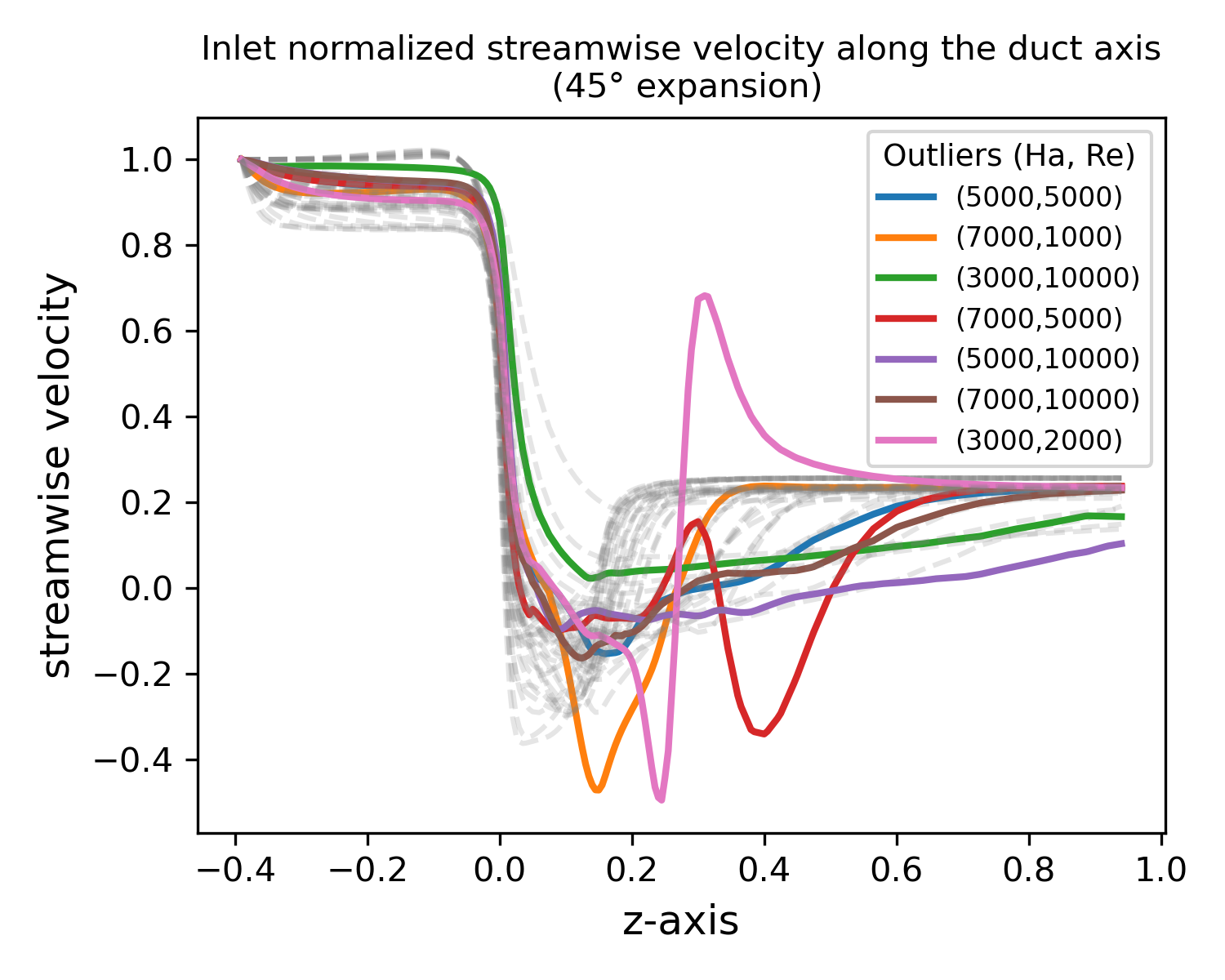} 
    \caption{Inlet normalized pressure (left) and streamwise velocity distributions (right) along the duct centerline for expansion angles 
$\theta = 45^\circ$. 
Grey dashed lines represent the bulk of the simulations; solid colored lines highlight the cases flagged as anomalous by the PCA monitoring charts (Figure~\ref{fig:PCA_45deg}), with their $(\text{Ha}, \text{Re})$ values indicated in the legend. The anomalous simulations exhibit significant deviations from the main cluster, most notably large pressure troughs near the expansion region.}
    \label{fig:all_norm}
\end{figure}

To verify that the anomalies flagged by the PCA monitoring charts correspond to physically atypical simulations, Figures~\ref{fig:all_norm} show the inlet normalized pressure and streamwise velocity profiles along the duct axis. For most simulations, the normalized pressure profiles collapse onto a narrow band, and the velocity profiles, while exhibiting greater variation, follow a recognizable pattern: a sharp drop near the expansion ($z \approx 0$) followed by a stabilization downstream. The simulations flagged as anomalous in Figure~\ref{fig:PCA_45deg}, highlighted in solid color with their $(\text{Ha}, \text{Re})$ values in the legends, clearly deviate from this behavior. In the pressure field, they reach magnitudes several times larger than the main cluster, with deep troughs near the expansion. In the velocity field, they display irregular oscillations and flow reversal which is absent from the remaining simulations. This provides a visual confirmation that the AD workflow correctly identifies simulations with irregular flow features. 

\section{Numerical experiments}
\label{sec:results}

This section presents numerical results demonstrating the performance of the GP surrogate and the usefulness of its predictive uncertainty as an indicator of surrogate error. We proceed in two stages. In the first (Section~\ref{sec:fix_split}), we fix a single representative training-testing division, shown in Figure~\ref{fig:all_data}, and examine individual predictions in detail.
This setting allows each test case, associated with $(\text{Ha}, \text{Re})$ values, to be inspected against its ground-truth simulation, providing insights on where and why the surrogate succeeds or fails. We
reconstruct the full pressure and velocity fields in Section~\ref{sec:results:full_field}, the centerline pressure distribution in Section~\ref{sec:results:pressure_dist}, and the centerline streamwise
velocity and recirculation length in Section~\ref{sec:results:recir_length}. In the second stage (Section~\ref{sec:random_split}), we evaluate the GP predictive uncertainty as a confidence indicator. We
evaluate over $20$ random training-testing divisions, which both confirms that the fixed-split observations are representative and provides the sufficient sample size to measure how reliably the predictive uncertainty flags inaccurate predictions. Throughout, the PCA-based anomaly score of Section~\ref{sec:anomaly} serves as a baseline of comparison. For the GP surrogates, we employ a Mat\'ern-5/2 kernel with automatic relevance determination, and for the PCA representation we retain $r = 41$ components, corresponding to the size of the training set. These configurations are chosen
through a model selection study.

\subsection{An illustrative fixed training–testing division}
\label{sec:fix_split}

\subsubsection{Full pressure and velocity fields}
\label{sec:results:full_field}

\noindent

\begin{figure}[h]
    \centering
    \includegraphics[width=0.32\textwidth]{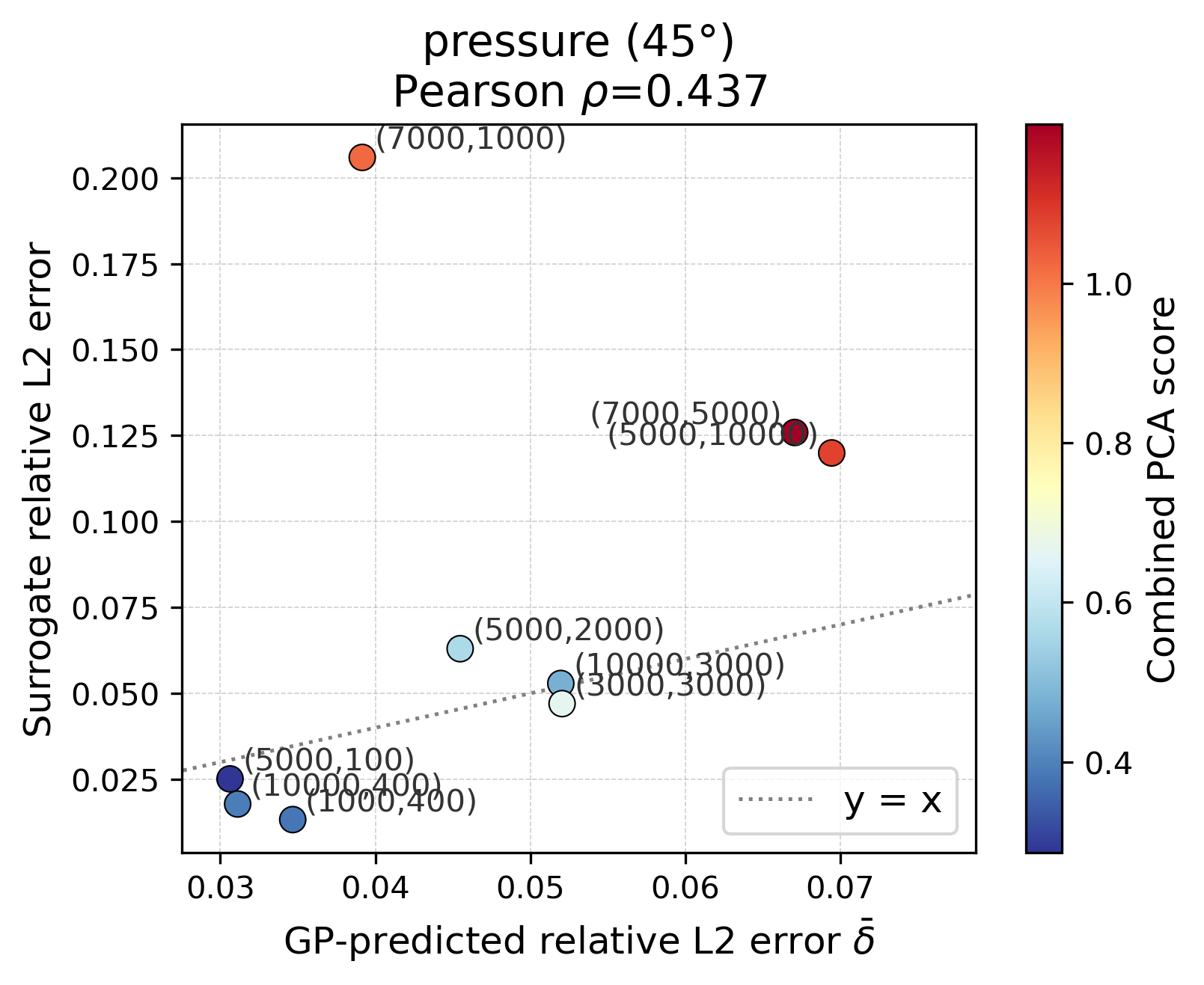} 
    \includegraphics[width=0.32\textwidth]{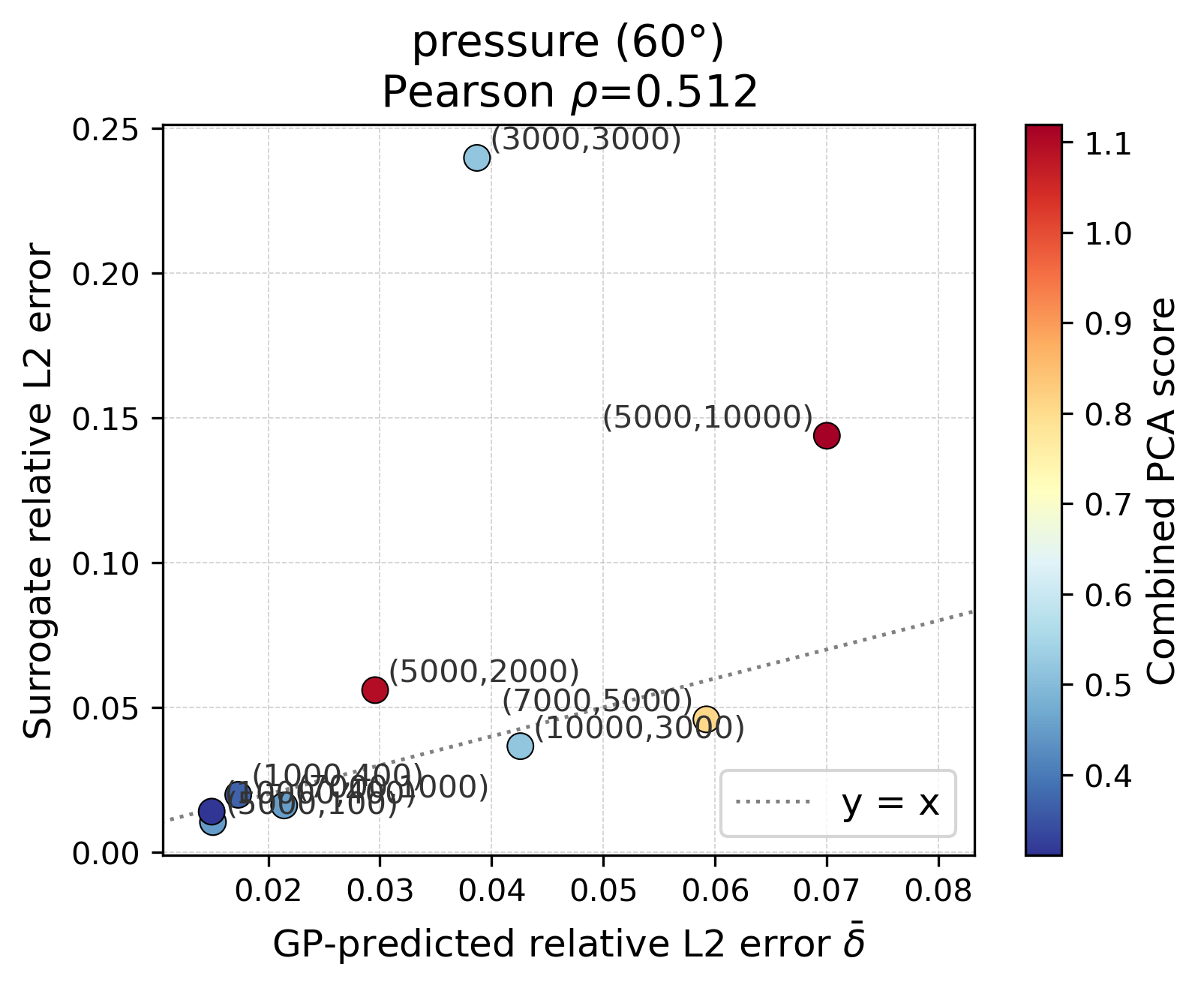} 
    \includegraphics[width=0.32\textwidth]{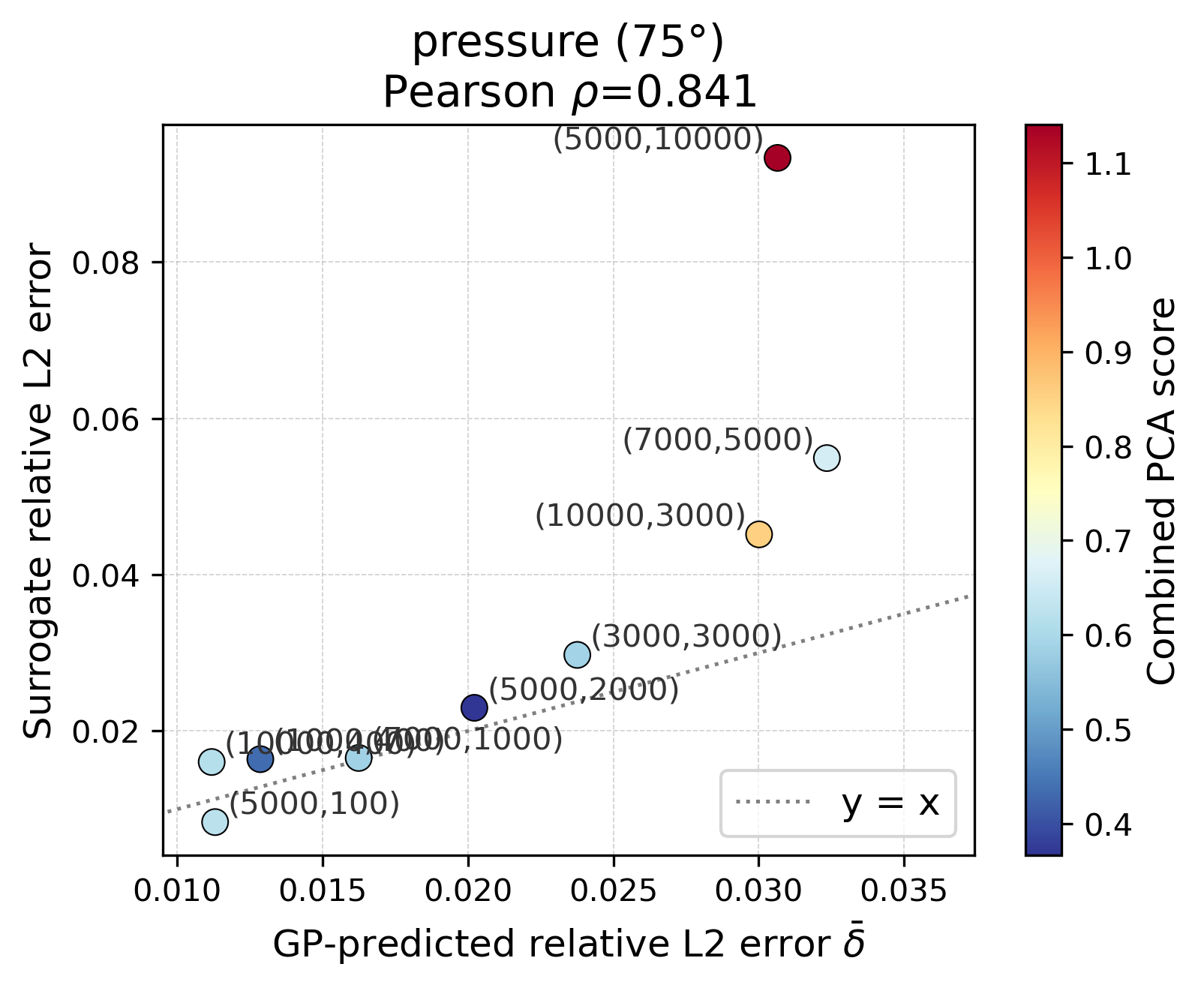} 
    \caption{GP surrogate {actual error versus GP-predicted error} for the
\textbf{pressure} field at expansion angles $\theta = 45^\circ$ (left),
$60^\circ$ (middle), and $75^\circ$ (right). Each point is annotated with its $(\text{Ha}, \text{Re})$ values. Point color
encodes the PCA-based anomaly score. The Pearson correlation between the
two quantities is reported above each panel. {Larger GP-predicted error
is broadly associated with larger actual error and higher anomaly score}.}
    \label{fig:error_p}
\end{figure}

\begin{figure}[h]
    \centering
    \includegraphics[width=0.32\textwidth]{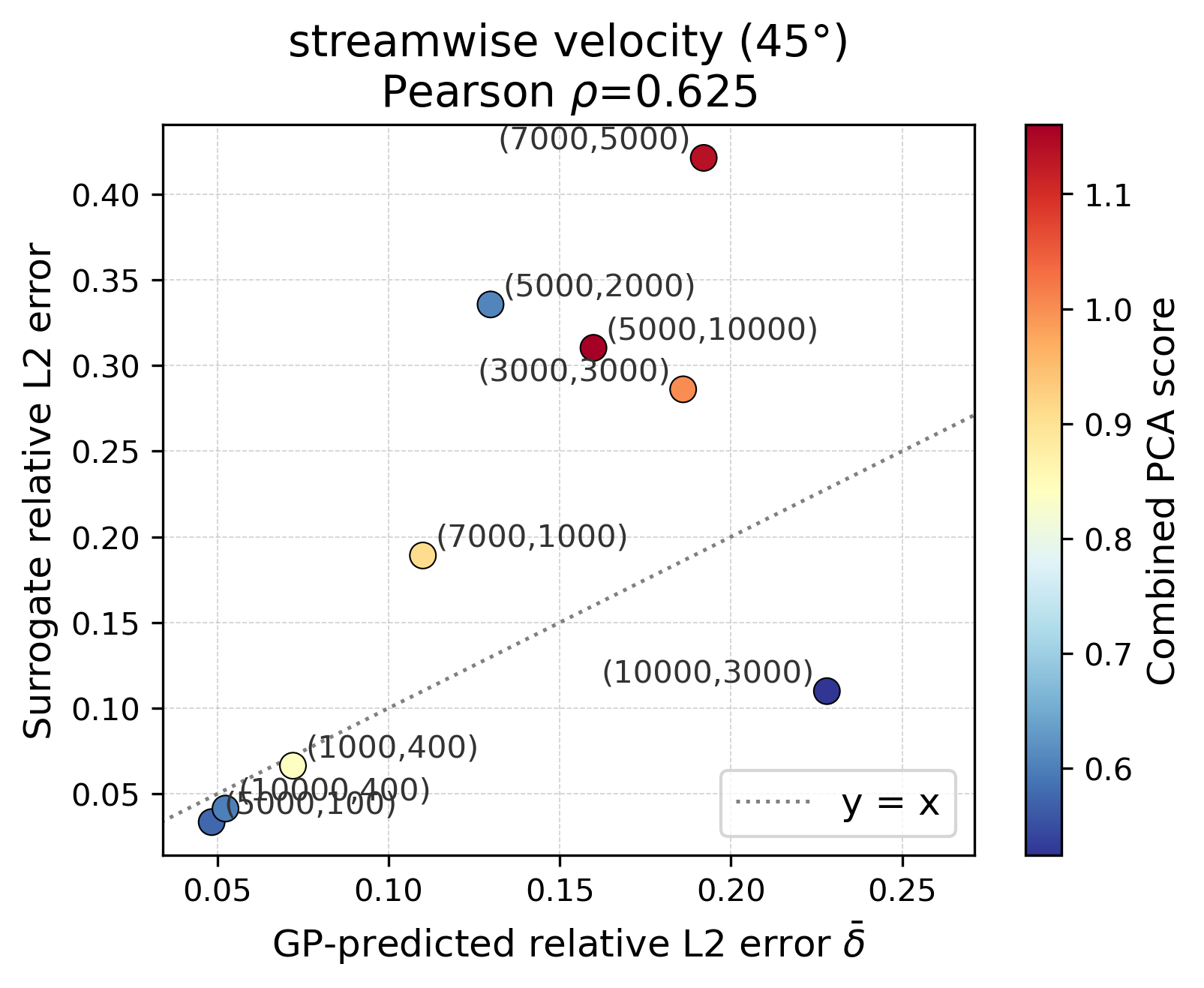} 
    \includegraphics[width=0.32\textwidth]{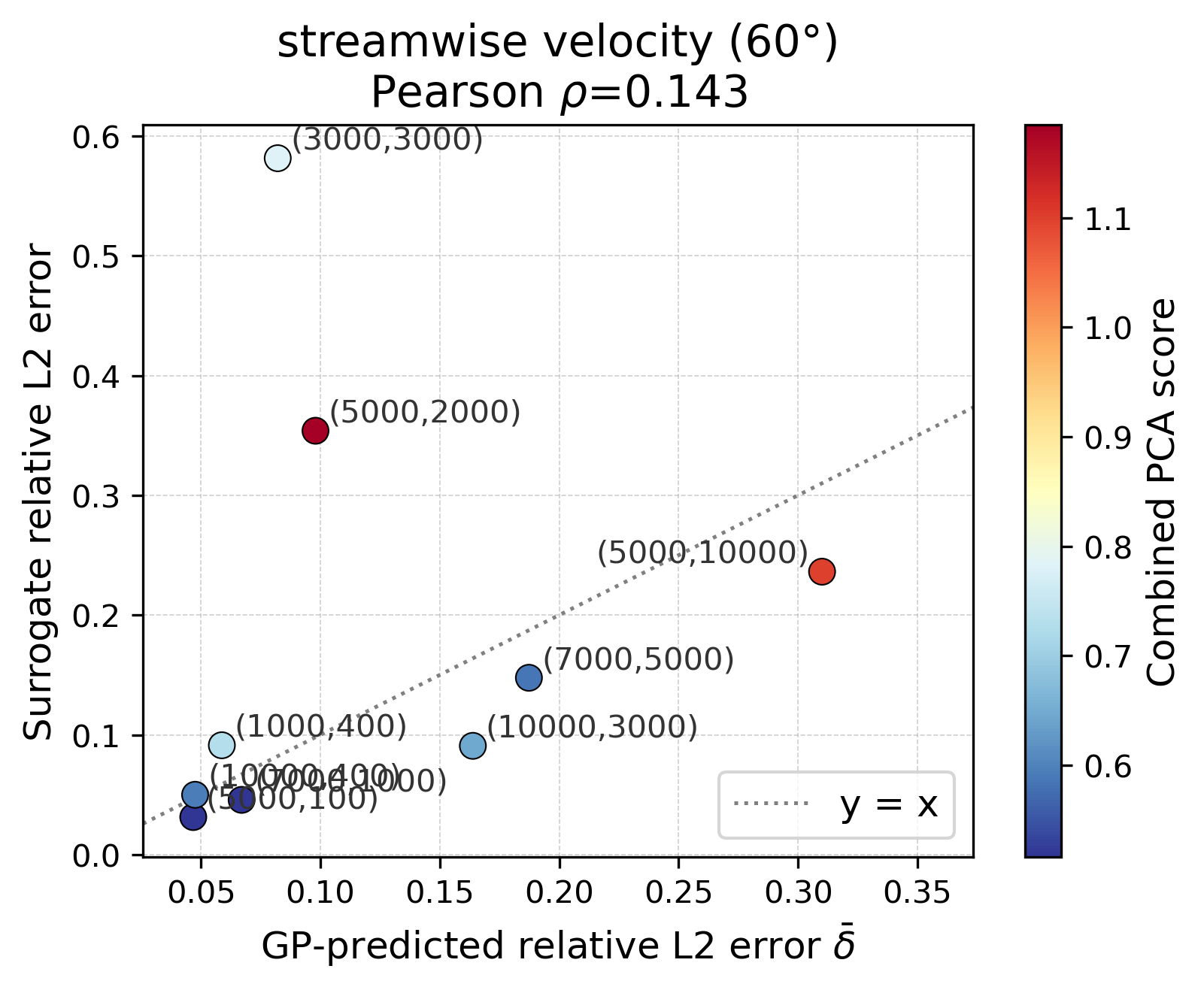} 
    \includegraphics[width=0.32\textwidth]{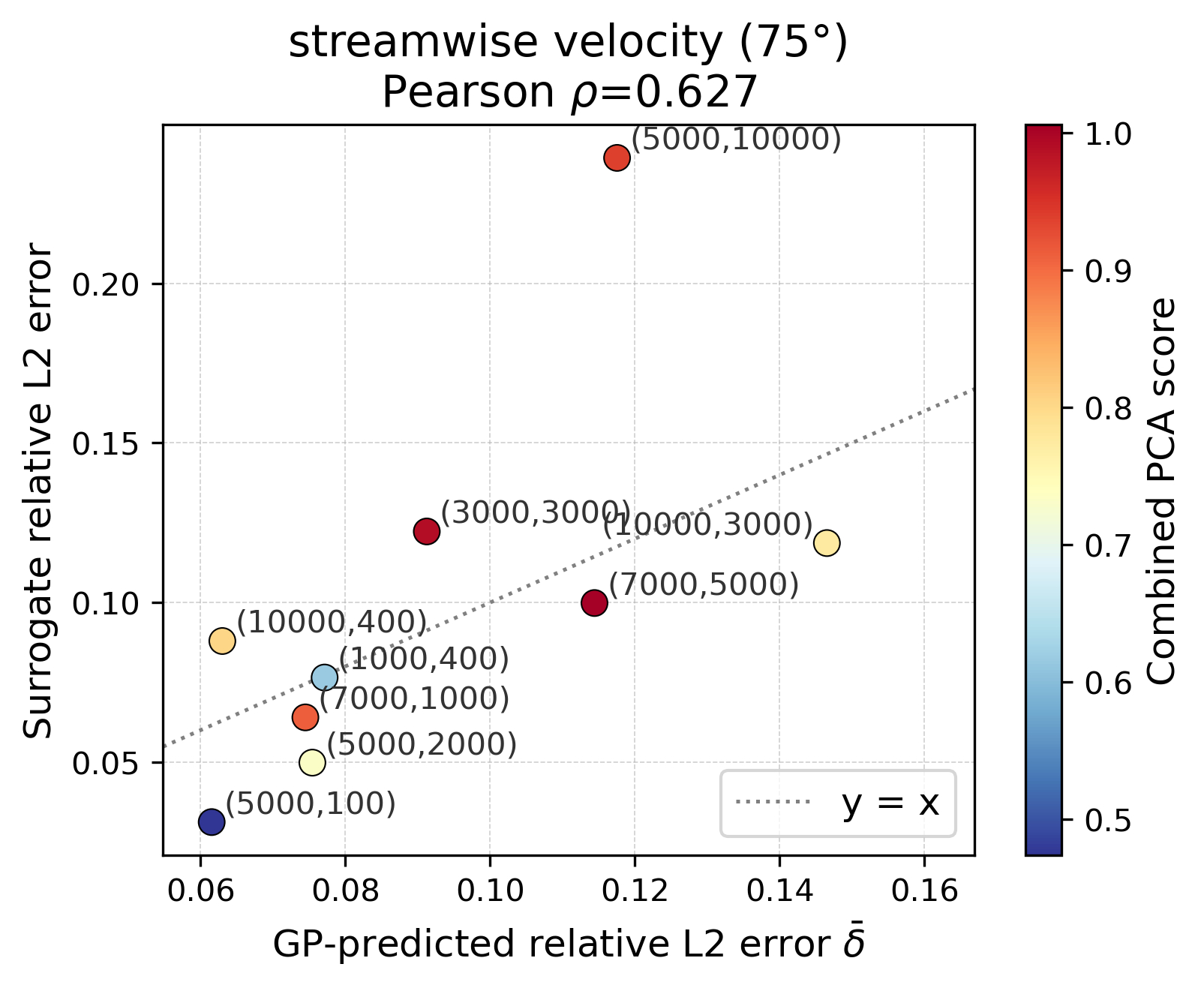} 
    \caption{GP surrogate {actual error versus GP-predicted error} for the
\textbf{streamwise velocity} field at expansion angles $\theta = 45^\circ$
(left), $60^\circ$ (middle), and $75^\circ$ (right). Each point is a test case annotated with $(\text{Ha}, \text{Re})$ and colored by the combined PCA anomaly
score, with the Pearson correlation shown above each panel.}
    \label{fig:error_v_x}
\end{figure}

We start by examining, on the fixed split, the GP surrogate error and how it relates to the predictive uncertainty for the full pressure and streamwise velocity fields. {We summarize the predictive uncertainty of each test case as the \emph{GP-predicted relative error} $\bar{\delta}$. Under the GP posterior, the deviation $\delta$ between the true field and the posterior-mean prediction is a random field whose distribution is available at prediction time. 
Since the PCA basis is orthonormal, for queried input $\bm v'$,
\begin{equation}
\label{eq:delta_bar}
\bar{\delta}
=\frac{\bigl(\mathbb E\|\delta\|_2^2\bigr)^{1/2}}
{\|\widehat f(\bm v')\|_2}
=\frac{\bigl(\sum_{i=1}^{r}(\sigma'_i)^2\bigr)^{1/2}}
{\|\widehat f(\bm v')\|_2},
\end{equation}
where $\sigma'_i$ is the GP predictive standard deviation of the $i$-th PCA coefficient, and $\widehat f(\bm v')$ is the GP predicted mean of the normalized field. For pressure,
$
\widehat f(\bm v')=\bar p+\sum_{i=1}^{r}\mu'_i\phi_i,
$
where $\mu'_i$ is the GP predictive mean of the $i$-th PCA coefficient.} Figures~\ref{fig:error_p} and~\ref{fig:error_v_x} contain, for each of the nine test cases, {the surrogate relative $L^2$ error against $\bar{\delta}$ at the three expansion angles; each point is annotated with its $(\text{Ha}, \text{Re})$ values and colored by the combined PCA anomaly score \eqref{eq:combined_pca_score}. The dotted line marks $y = x$, where the actual error equals the GP-predicted error. Four observations follow. }

\begin{enumerate}
\item The surrogate is accurate for most test cases: the relative $L^2$ error stays below $10\%$ in $22/27$ pressure cases and below $20\%$ in $19/27$ the velocity cases, confirming that a GP trained on only $41$ samples reconstructs the fields reasonably, with the larger errors confined to a few extreme cases. 

\item {Larger surrogate errors are generally associated with larger GP-predicted errors. The strength of this connection varies with geometry and field: it is strong for pressure at $75^\circ$ (correlation coefficient $\rho = 0.84$) but considerably weaker at $45^\circ$ ($\rho = 0.44$) and for velocity at $60^\circ$ ($\rho = 0.14$), but the positive trend holds in every case. The GP-predicted error is close to the actual error in the regular flow regimes, but underestimates it in the extreme cases.}

\item High-error, high-uncertainty test cases are also those with high anomaly scores (warm colors), indicating that {the GP-predicted error} and the PCA-based anomaly diagnostic largely agree on which predictions are unreliable. 

\item The least accurate cases cluster at high Hartmann and/or Reynolds numbers, consistent with the anomaly distribution reported in Section~\ref{sec:anomaly}. These observations indicate that the regions of poor accuracy are driven by data anomalies and/or sparsity rather than being random, and that the GP predictive uncertainty carries useful information about where the surrogate is inaccurate.
\end{enumerate}

Table~\ref{tab:gp_corr} compares the correlation of GP surrogate error with the two error indicators, the GP {predicted relative error} and the combined PCA
anomaly score. The two are comparable: each is the stronger indicator in three of the six cases, and both correlate positively with error throughout, though the strength varies across geometries and fields. The main difference is practicality. The PCA anomaly score is computed from the entire simulation dataset, including the ground-truth test field the surrogate is meant to predict, whereas the {GP-predicted error} is obtained from the training data alone and is available at prediction time, before any simulation is run at the queried parameters. Thus, only the {GP-predicted error} can be used to assess the reliability of a surrogate prediction at a new parameter.

{
\begin{table}[htbp]
  \centering
  \begin{tabular}{|c|c|c|}
    \hline
    Case & \makecell{GP error and\\GP-predicted error $\bar{\delta}$} & \makecell{GP error and\\Combined PCA score} \\
    \hline
    pressure ($45^\circ$) & 0.44 & 0.86 \\
    pressure ($60^\circ$) & 0.51 & 0.32 \\
    pressure ($75^\circ$) & 0.84 & 0.83 \\ \hline
    velocity ($45^\circ$) & 0.63 & 0.67 \\
    velocity ($60^\circ$) & 0.14 & 0.58 \\
    velocity ($75^\circ$) & 0.63 & 0.57 \\
    \hline
  \end{tabular}
\caption{Pearson correlation between the GP surrogate error and two confidence indicators (the GP-predicted relative error $\bar{\delta}$ and the combined PCA
anomaly score) for the pressure and streamwise velocity fields at the three
expansion angles.}
  \label{tab:gp_corr}
\end{table}
}

\subsubsection{Centerline pressure distribution}
\label{sec:results:pressure_dist}

We next examine the accuracy of the GP surrogate in reconstructing {centerline pressure profiles} along the duct axis, defined as in \eqref{def:p_centerline}. 
For brevity, we only present the $45^\circ$ case here (Figure~\ref{fig:p_centerline_45deg}); similar conclusions hold for the other two angles (see Appendix \ref{app:centerline}). 
This QoI is extracted from the full pressure surrogate in Section~\ref{sec:results:full_field}. In each subplot, the ground-truth simulation (solid black curve) is compared against the GP prediction (blue dashed curve). 
The GP surrogate achieves good agreement with the ground-truth simulations for most test cases, accurately reproducing the characteristic pressure drop across the expansion, the subsequent recovery, and the downstream relaxation. Typical relative $L^2$ errors remain below $10\%$, where the GP prediction is nearly indistinguishable from the ground truth. Larger discrepancies occur at high Hartmann or Reynolds numbers $(\text{Ha}, \text{Re}) = (7000,1000)$ and $(5000,10000)$), coinciding with those assigned high anomaly combined score.

\begin{figure}[H]
    \centering
    \includegraphics[width=0.9\textwidth]{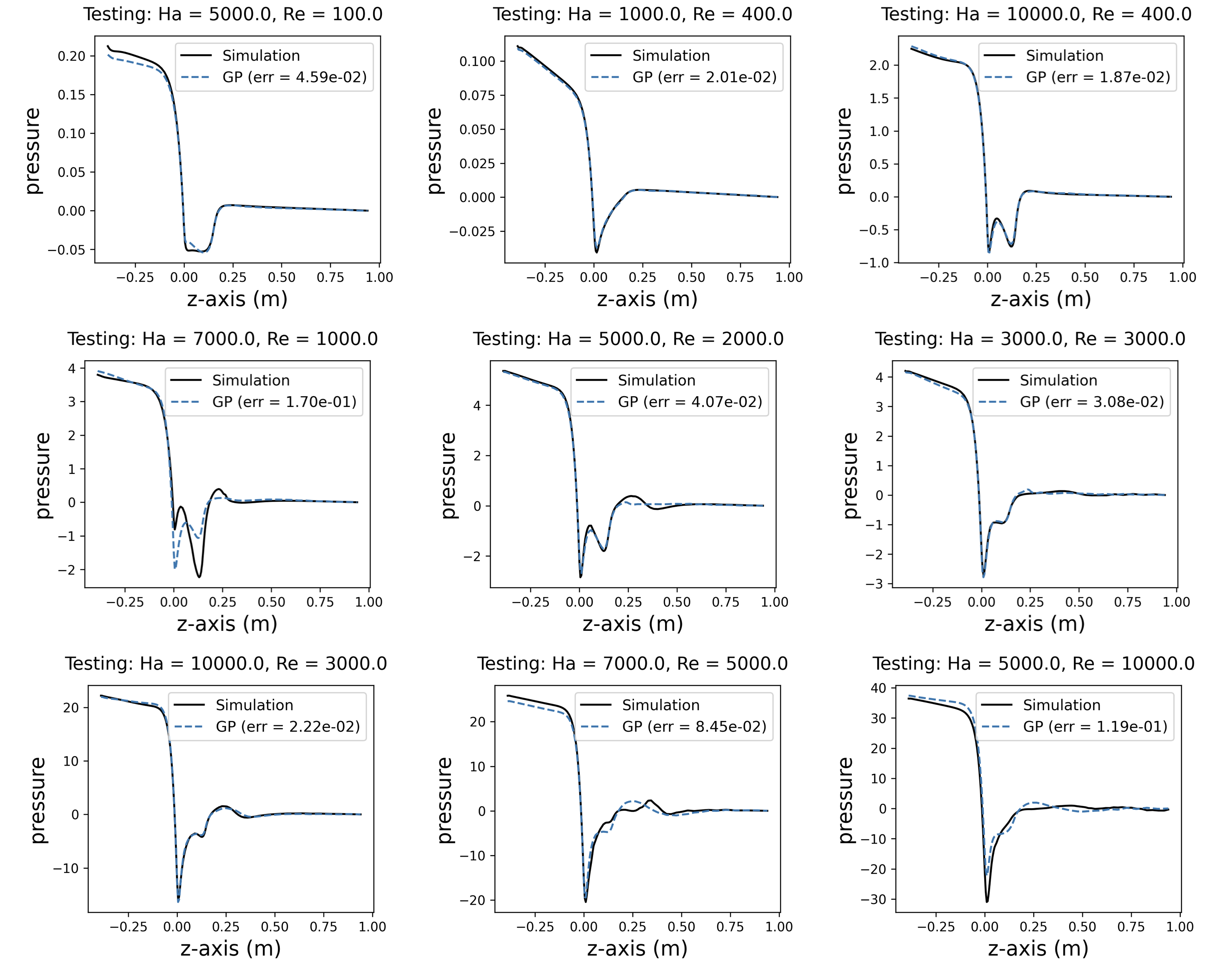} 
    \caption{Reconstruction of centerline \textbf{pressure} distributions for all test cases at the {45$^\circ$} expansion angle case. For each pair of $(\text{Ha},\text{Re})$ parameters, the simulation output (solid black line) is compared against the GP surrogate (blue dashed line). The relative 
 $L^2$ error for each surrogate is reported in the legend of each subplot.}
    \label{fig:p_centerline_45deg}
\end{figure}

\subsubsection{Centerline streamwise velocity and recirculation length}
\label{sec:results:recir_length}

\begin{figure}[H]
    \centering
    \includegraphics[width=0.9\textwidth]{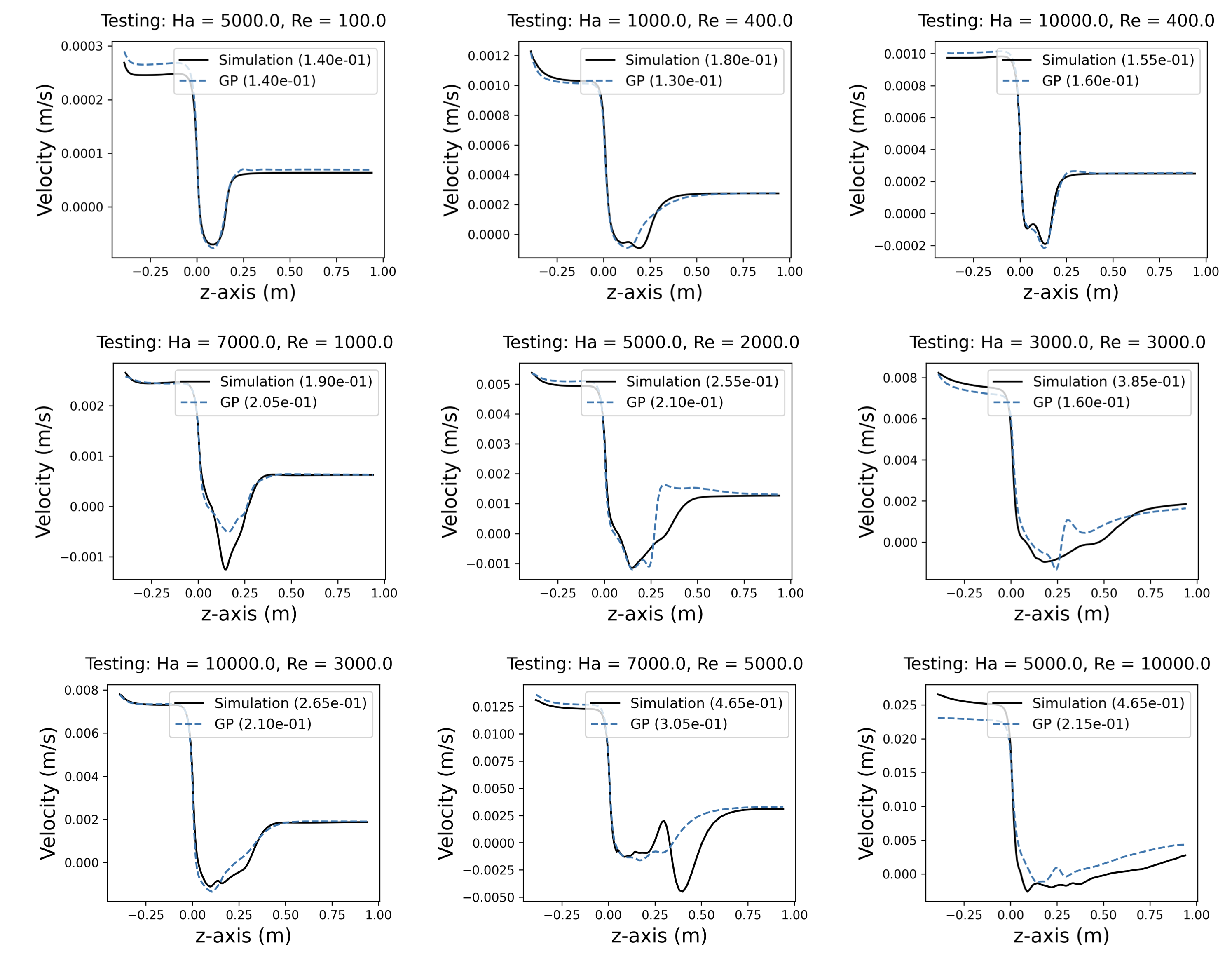} 
    \caption{Reconstruction of centerline streamwise \textbf{velocity} and surrogate estimates of recirculation length for all test cases at the {45}$^\circ$ expansion angle case. For each pair of $(\text{Ha},\text{Re})$ parameters, the simulation output (solid black line) is compared against the GP surrogate (blue dashed line). The recirculation length for the simulation and GP surrogate is reported in the legend of each subplot.}
    \label{fig:v_centerline_45deg}
\end{figure}

Figure~\ref{fig:v_centerline_45deg} presents the reconstruction of the centerline streamwise velocity and the associated recirculation length, defined as in \eqref{def:r_length}, for all nine test cases with $45^\circ$ expansion angle. 
The recirculation length extracted from each curve is reported directly in the subplot legends. 
GP surrogate reproduces the overall shape of the centerline velocity profile with reasonable accuracy for most test cases, correctly capturing the sharp velocity drop at the expansion, the formation of the recirculation bubble, and the gradual downstream recovery. The largest discrepancies occur in test cases with high predictive uncertainty and high anomaly score: $(\text{Ha},\text{Re}) = (7000,5000)$, $(\text{Ha},\text{Re}) =(3000,3000)$ and $(\text{Ha},\text{Re}) =(5000,10000)$, which exhibit sharper velocity gradients, stronger and more extended recirculation zones, or secondary drops. Estimating the recirculation length is particularly challenging: even small under- or over-predictions of the local velocity near the reattachment point can produce substantial shifts in the inferred reattachment location. This sensitivity accounts for the larger variability observed in the surrogate-predicted recirculation lengths, e.g., when $(\text{Ha},\text{Re}) = (1000,400)$ and $(\text{Ha},\text{Re}) = (10000,3000)$.

\subsection{Random training–testing division}
\label{sec:random_split}

We extend the evaluation of GP surrogate with $20$ random training-testing divisions. This extension serves two goals: i) confirming that the fixed-split observations in Section \ref{sec:fix_split} are representative; ii) providing enough test cases to quantitatively measure how reliably the GP predictive uncertainty identifies inaccurate predictions.

\begin{figure}[h]
    \centering
    \includegraphics[width=0.99\textwidth]{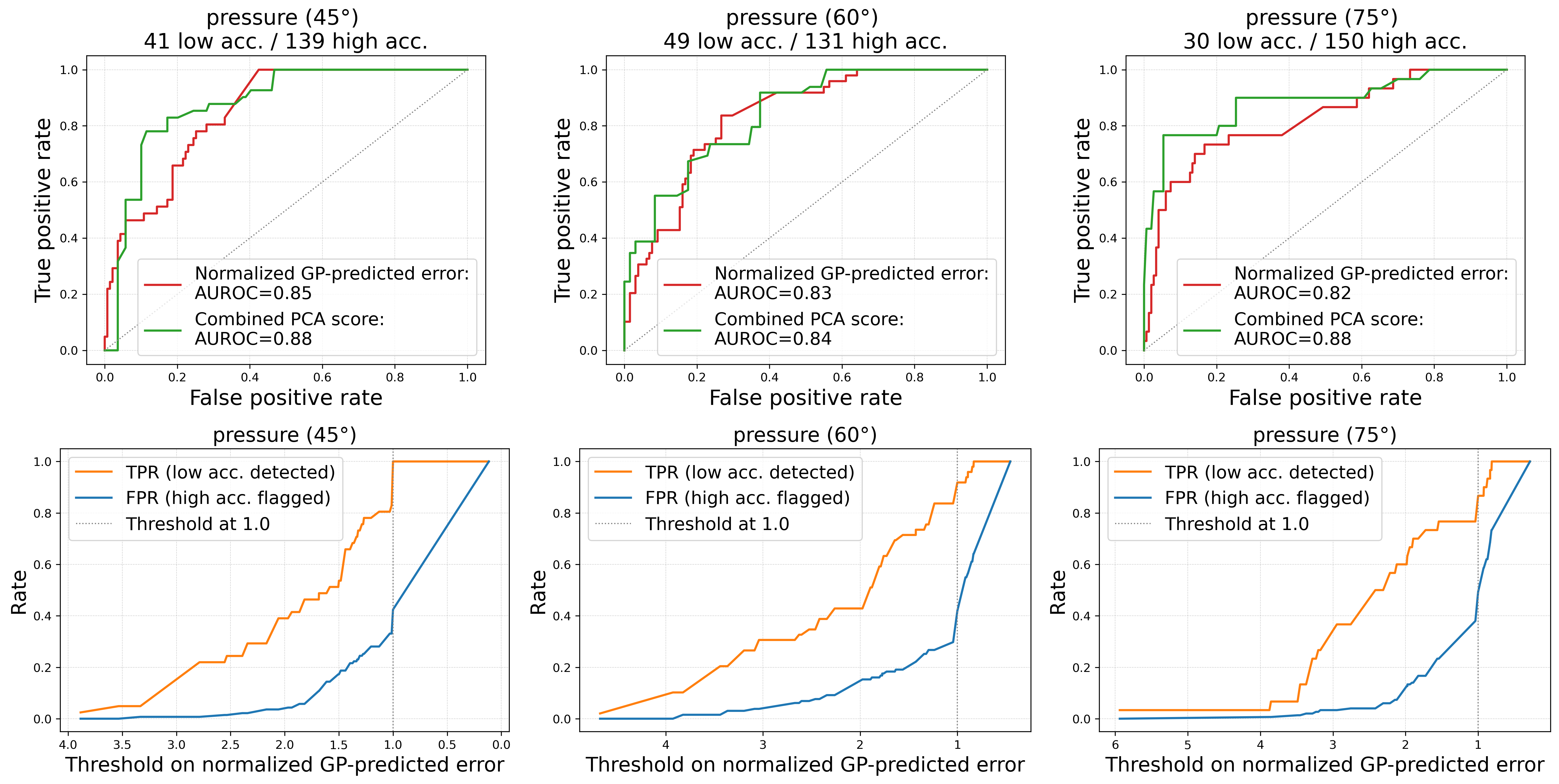} 
    \caption{Detection of low-accuracy GP predictions for the \textbf{pressure} field at $\theta = 45^\circ$, $60^\circ$, and $75^\circ$, pooled over $20$ random splits; a prediction is low-accuracy if its relative $L^2$ error exceeds $10\%$ (class counts above each column). \textbf{Top:} ROC curves for the normalized {GP-predicted error} and the combined PCA score, with AUROC in the legends.
\textbf{Bottom:} true- and false-positive rates for the normalized {GP-predicted error} as its flagging threshold is swept, with the dotted line at the threshold value $1.0$. The GP uncertainty detects inaccurate predictions comparably to the PCA anomaly detector, without requiring ground-truth data.}
    \label{fig:general_p}
\end{figure}

\begin{figure}[h]
    \centering
    \includegraphics[width=0.99\textwidth]{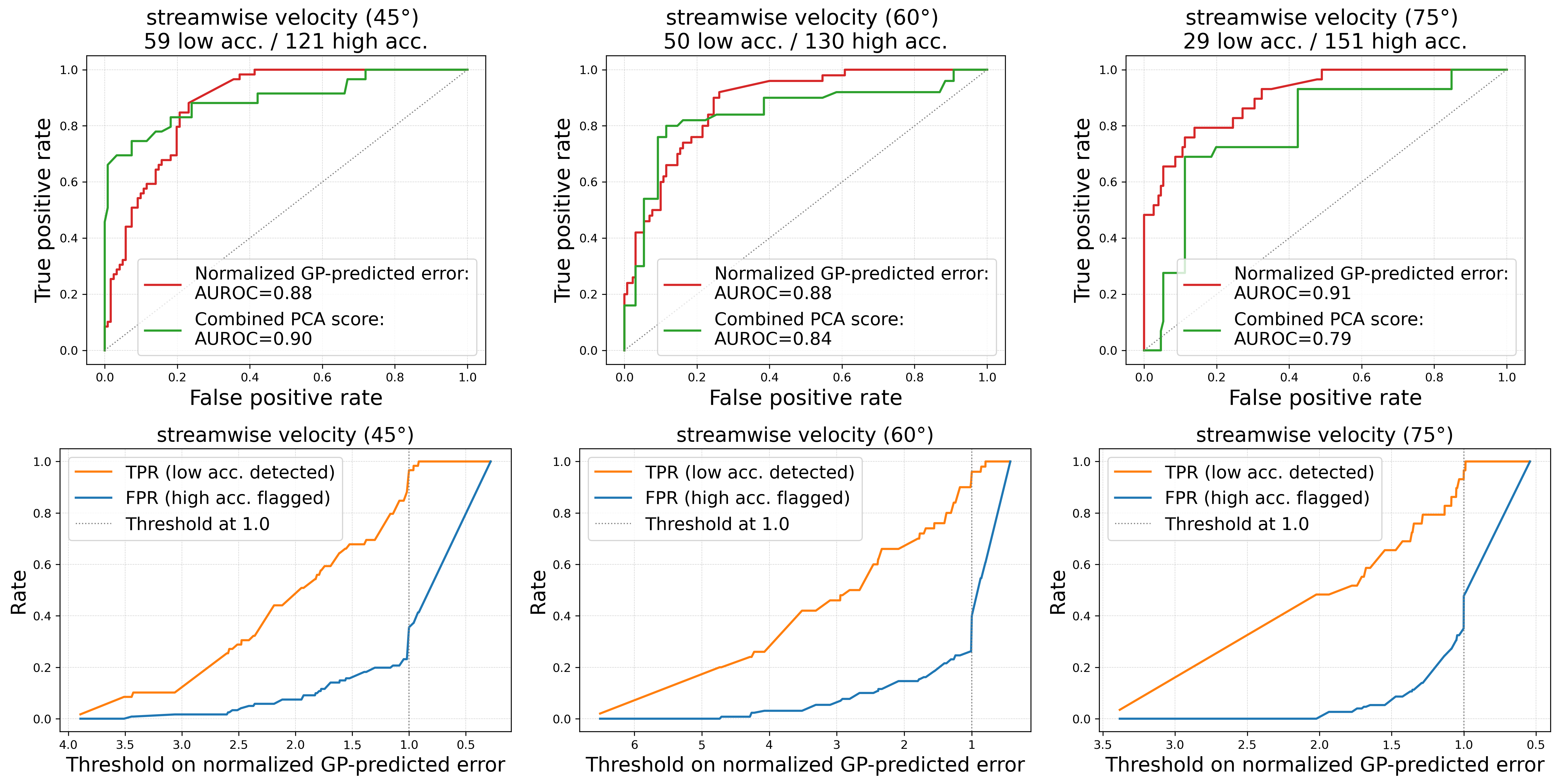} 
    \caption{Detection of low-accuracy GP predictions for the \textbf{streamwise velocity} field at $\theta = 45^\circ$, $60^\circ$, and $75^\circ$, pooled over $20$ random splits; a prediction is low-accuracy if its relative $L^2$ error exceeds $20\%$. Top: ROC curves for the normalized {GP-predicted error} and combined PCA score (AUROC in legends); bottom: threshold sweep for the normalized {GP-predicted error}.}
    \label{fig:general_v_x}
\end{figure}

Labeling a prediction as \emph{low-accuracy} when its relative $L^2$ error exceeds $10\%$ for pressure and $20\%$ for velocity, the pooled test cases divide into $41/139$ low/high-accuracy for pressure and $59/121$ for velocity at $45^\circ$, with similar rates at $60^\circ$ and $75^\circ$ (see Figures~\ref{fig:general_p} and~\ref{fig:general_v_x}).
Thus roughly $70$--$85\%$ of surrogate predictions meet the accuracy threshold across all geometries, consistent with the fixed training-testing split results. The remaining low-accuracy predictions are the ones we aim to identify, which is the concern of the next analysis.

Here, {we consider two continuous indicators to flag low-accuracy prediction.} The first is the combined PCA anomaly score, which requires the entire dataset and therefore serves as a reference. {The second is the GP-predicted relative error, available without ground-truth test data. Since the fixed split results (Figures~\ref{fig:error_p} and \ref{fig:error_v_x}) show $\bar{\delta}$ underestimates the actual error in anomalous cases, we normalize it by the median predicted error in each test batch. This dimensionless ratio preserves the within-batch ranking while expressing each prediction relative to the batch's typical predicted error, providing a consistent threshold across batches without requiring accurate error estimates.}

The top rows of Figures~\ref{fig:general_p} and~\ref{fig:general_v_x} show the resulting receiver operating characteristic (ROC) curves. The normalized {GP-predicted error} detects low-accuracy predictions with an area under the ROC curve (AUROC) between $0.82$ and $0.91$ across all fields and geometries, comparable to the combined PCA anomaly score (AUROC $0.79$--$0.90$), and neither indicator dominates the other across cases. This confirms the observation in the fixed-split case is general: the GP predictive uncertainty detects low-accuracy predictions as well as PCA-based anomaly detector, but it requires no ground-truth test data.

The bottom rows detail how the detection rates vary {with the threshold on the normalized GP-predicted error}. As the threshold is lowered, the true-positive rate (TPR), corresponding to low-accuracy predictions correctly detected, rises quickly while the false-positive rate (FPR), corresponding to high-accuracy predictions incorrectly flagged, stays low, so that many inaccurate predictions are caught at a modest false-alarm cost. Because the threshold is expressed in units of the batch median, it transfers across problems and suggests some practical checkpoints. A threshold of $1.0$ (flagging any prediction whose standard deviation exceeds the batch median) is a conservative choice: it captures over $80\%$ of the low-accuracy predictions while keeping false alarms moderate ($\sim 40\%$). More relaxed threshold {of $1.5$} reduces false alarms further ($10$-$20\%$) at the cost of missing some low-accuracy predictions (detection rates $60$-$70\%$). {In practice, a threshold between $1.0$ and $1.5$ offers a useful range, and the sweep curves let a practitioner choose the balance that best suits their problem}; that is, whether catching every inaccurate prediction or minimizing false alarms is the priority.

\section{Conclusion}
\label{sec:conclusion}

Building on our earlier evaluations in straight ducts~\cite{tran2025surrogate}, this work advances surrogate modeling to a rectangular duct with an expansion, a configuration representative of blanket geometries, and focuses on GP regression for its ability to learn from limited, unstructured data and, uniquely among the methods we have studied, to attach a predictive uncertainty to every prediction.

Our study evaluates the GP surrogate on full pressure and velocity fields and their centerline distributions, across three expansion angles and a wide range of Hartmann and Reynolds numbers. The GP achieves good accuracy in regular flow regimes from only $41$ training samples, with the pressure field consistently easier to approximate than the streamwise velocity field, while accuracy is reduced at high Hartmann and/or Reynolds numbers where the flow is more complex and the training data sparser. Among the methods examined in our earlier work, sparse grid interpolation, while being the top performer in that structured-sampling setting, is not directly applicable to unstructured data; our study of sparse polynomial expansion on the present problem shows that it reaches comparable accuracy but provides no built-in measure of predictive confidence. The key advantage of the GP is precisely this built-in uncertainty: framed as a detection task over $20$ random training-testing divisions, the GP predictive uncertainty detects low-accuracy predictions with an AUROC comparable to a PCA-based anomaly score but requiring no ground-truth data. Expressed as the GP-predicted error normalized by the batch median, its threshold gives practitioners a guide for judging where a surrogate prediction can be trusted.

Future work will extend the framework to three-dimensional parameter spaces and multi-fidelity training, exploit the predictive uncertainty for adaptive sampling, and adopt efficient predictive uncertainty quantification tools for other surrogate methods, such as sparse polynomial expansion, that currently lack them.

\section*{Acknowledgment}
This work was supported by the U.S. Department of Energy, Office of Science, Advanced Scientific Computing Research and Fusion Energy Sciences programs, and accomplished at Oak Ridge National Laboratory (ORNL). ORNL is operated by UT-Battelle, LLC., for the U.S. Department of Energy under Contract DE-AC05-00OR22725.

\bibliography{reference}
\bibliographystyle{unsrt}

\newpage
\appendix
\section{Surrogate reconstruction of centerline profiles for the $60^\circ$ and $75^\circ$ expansion angles}
\label{app:centerline}

\begin{figure}[H]
    \centering
    \includegraphics[width=0.9\textwidth]{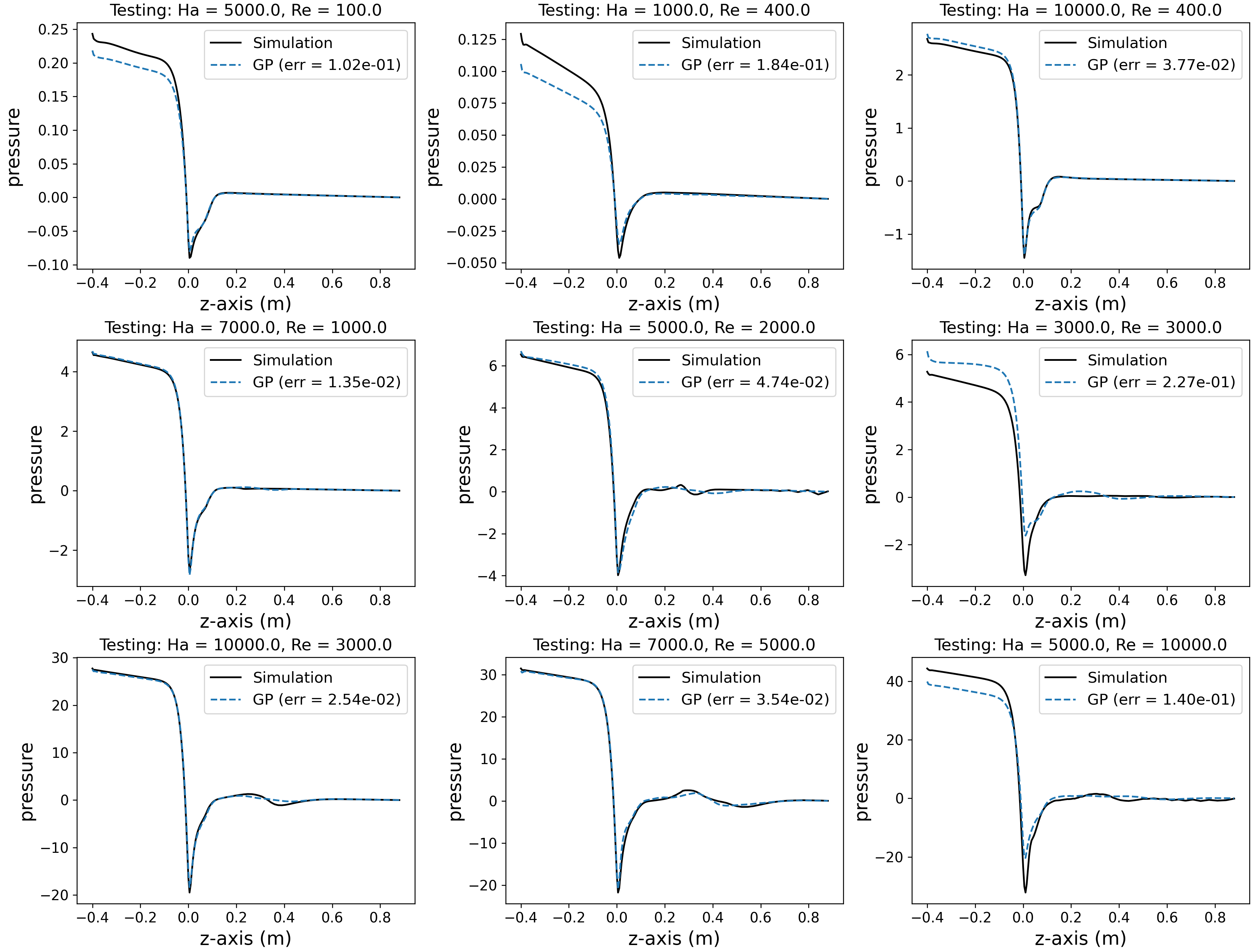}
    \caption{Reconstruction of centerline \textbf{pressure} distributions for all test cases at the {60$^\circ$} expansion angle case. For each pair of $(\text{Ha},\text{Re})$ parameters, the simulation output (solid black line) is compared against the GP surrogate (blue dashed line). The relative $L^2$ error for each surrogate is reported in the legend of each subplot.}
    \label{fig:p_centerline_60deg}
\end{figure}

\begin{figure}[p]
    \centering
    \includegraphics[width=0.9\textwidth]{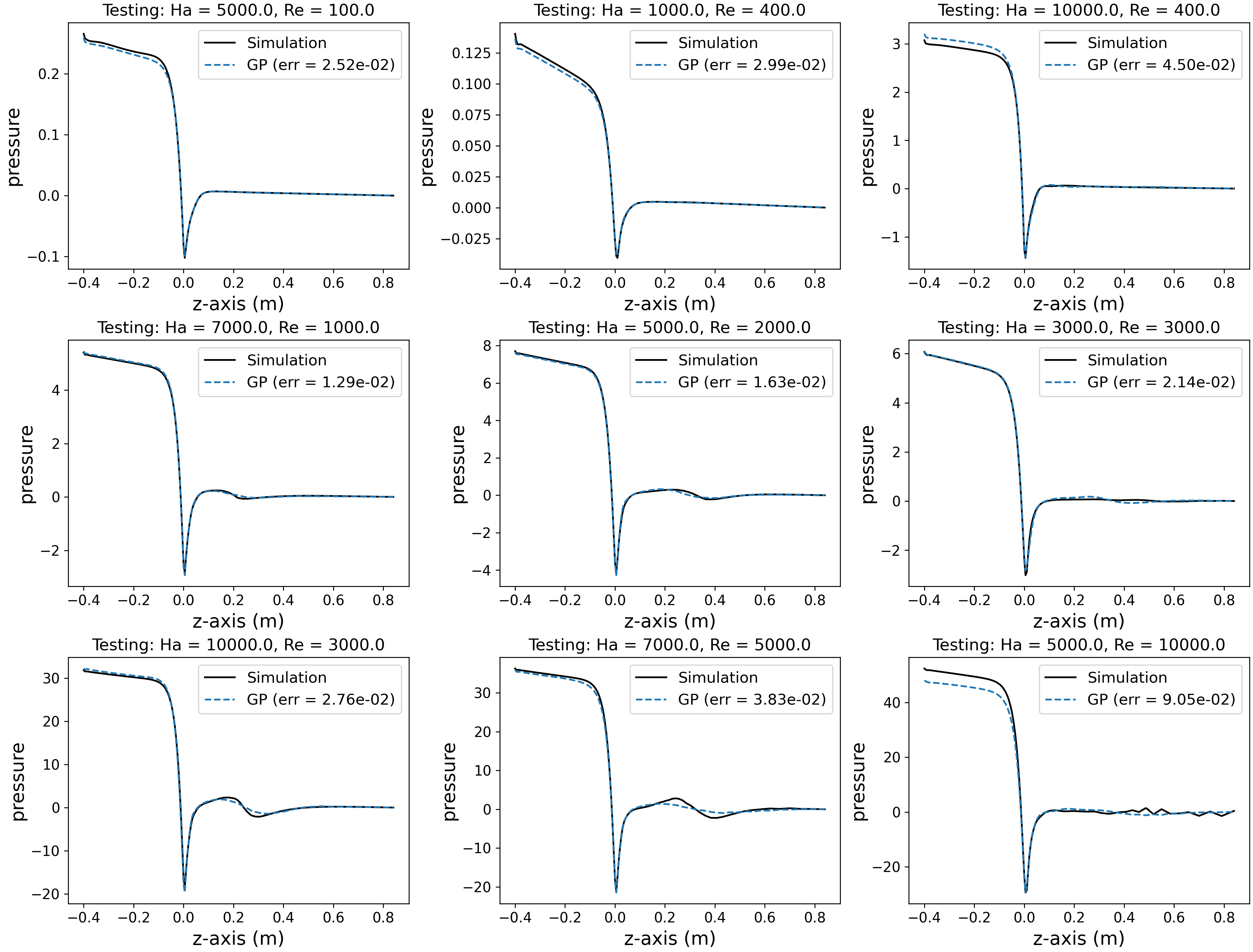}
    \caption{Reconstruction of centerline \textbf{pressure} distributions for all test cases at the {75$^\circ$} expansion angle case. For each pair of $(\text{Ha},\text{Re})$ parameters, the simulation output (solid black line) is compared against the GP surrogate (blue dashed line). The relative 
 $L^2$ error for each surrogate is reported in the legend of each subplot.}
    \label{fig:p_centerline_75deg}
\end{figure}

\begin{figure}[p]
    \centering
    \includegraphics[width=0.9\textwidth]{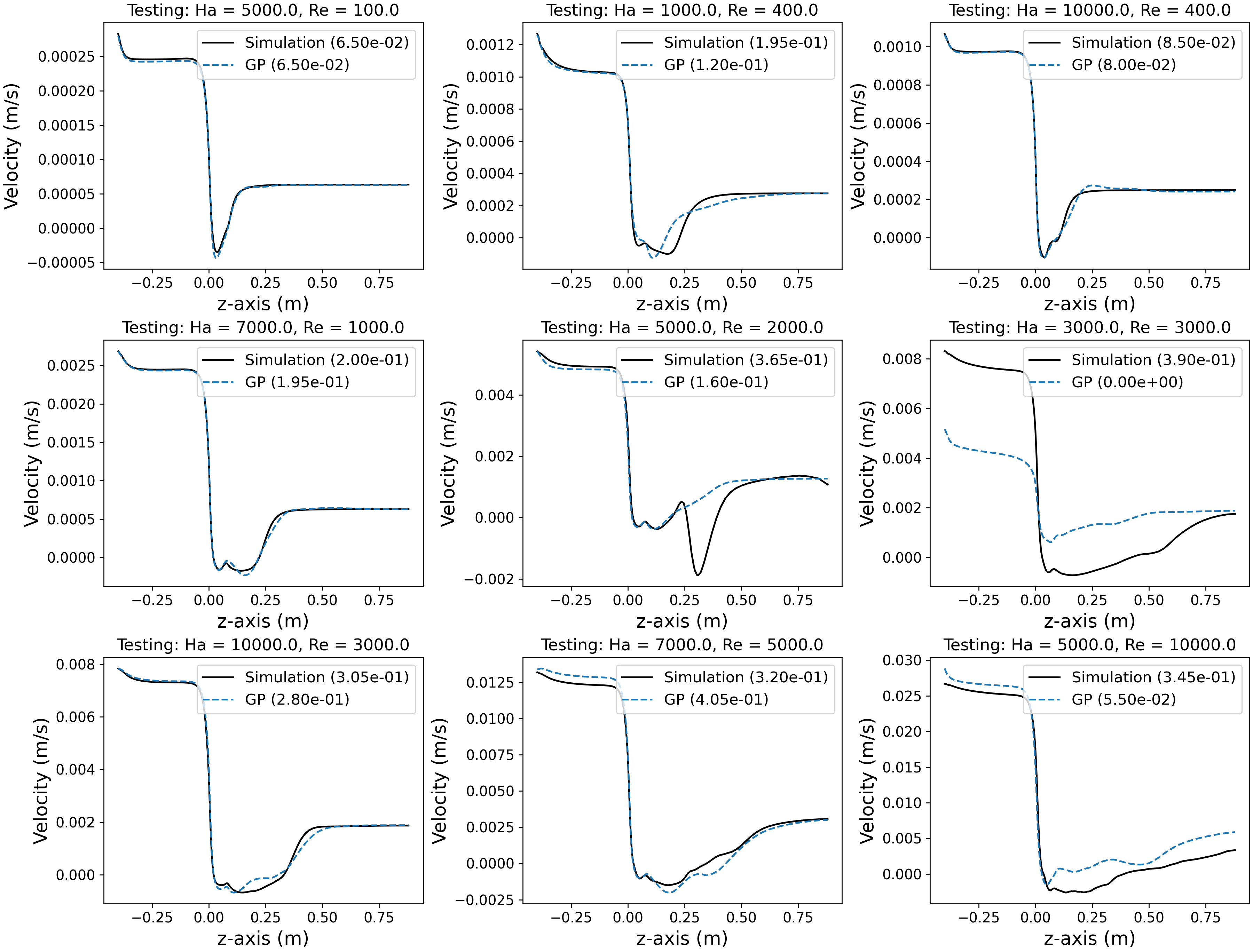}
    \caption{Reconstruction of centerline streamwise \textbf{velocity} and surrogate estimates of recirculation length for all test cases at the {60}$^\circ$ expansion angle case. For each pair of $(\text{Ha},\text{Re})$ parameters, the simulation output (solid black line) is compared against the GP surrogate (blue dashed line). The recirculation length for the simulation and GP surrogate is reported in the legend of each subplot.}
    \label{fig:v_centerline_60deg}
\end{figure}

\begin{figure}[p]
    \centering
    \includegraphics[width=0.9\textwidth]{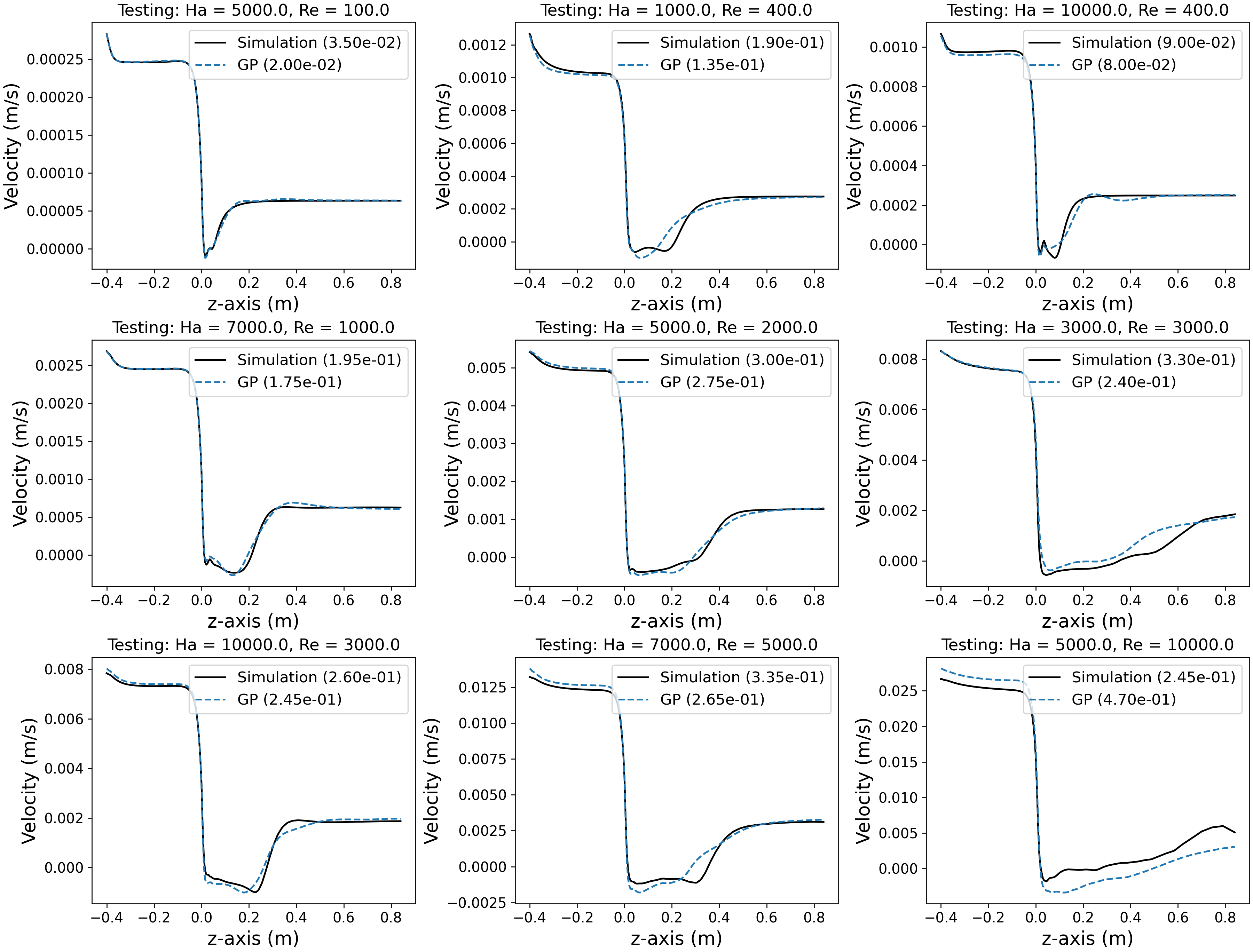}
    \caption{Reconstruction of centerline streamwise \textbf{velocity} and surrogate estimates of recirculation length for all test cases at the {75}$^\circ$ expansion angle case. For each pair of $(\text{Ha},\text{Re})$ parameters, the simulation output (solid black line) is compared against the GP surrogate (blue dashed line). The recirculation length for the simulation and GP surrogate is reported in the legend of each subplot.}
    \label{fig:v_centerline_75deg}
\end{figure}

\end{document}